\documentclass [12pt, reqno]{amsart} %ForRightEqnNumber%
\usepackage{times}
\usepackage{amsmath,amssymb,amsfonts,latexsym,eucal}
\usepackage[dvipsnames,svgnames,table]{xcolor}
\usepackage{enumitem}
\usepackage{tikz}

\allowdisplaybreaks[4] 

\newcommand\hlight[1]{\tikz[overlay, remember picture,baseline=-\the\dimexpr\fontdimen22\textfont2\relax]\node[rectangle,fill=white!50,rounded corners,fill opacity = 0.2,draw,thick,text opacity =1] {$#1$};}

\usepackage[bookmarksnumbered, colorlinks, linkcolor=red, citecolor=blue, plainpages]{hyperref}

\newtheorem{thm}{Theorem}[section]

\newtheorem{lem}[thm]{Lemma}
\newtheorem{prop}[thm]{Proposition}
\theoremstyle{definition}
\newtheorem{defn}[thm]{Definition}

\newtheorem{ques}[thm]{Question}
\theoremstyle{remark}

 \DeclareMathOperator{\RE}{Re}
 \DeclareMathOperator{\IM}{Im}

 \newcommand{\M}{\mathcal{M}}

 \newcommand{\N}{\mathbb{N}}

 \newcommand{\abs}[1]{\left\vert#1\right\vert}

 \newcommand{\norm}[1]{\left\Vert#1\right\Vert}

\begin{document}

\title[Noncommutative weighted $(C,\alpha)$-maximal inequalities for Lamperti operators]{Noncommutative maximal inequalities for modulated $(C,\alpha)$-ergodic averages associated with Lamperti operators}

\author[Chattopadhyay]{Arup Chattopadhyay}
\address{\hskip-\parindent
Arup Chattopadhyay, Department of Mathematics, IIT Guwahati, Guwahati-781039, India.}

\email{arupchatt@iitg.ac.in; 2003arupchattopadhyay@gmail.com}

\author[De]{Debabrata De$^{\ast}$}
\address{\hskip-\parindent
Debabrata De, Department of Mathematics, IIT Guwahati, Guwahati-781039, India.}
\email{debabratade.ju@gmail.com; debabratade.ju@iitg.ac.in}

\thanks{${\ast}$ Corresponding author.}

\author[Shaw]{Disha Shaw}
\address{\hskip-\parindent
Disha Shaw, Department of Mathematics, IIT Guwahati, Guwahati-781039, India.}

\email{s.disha@iitg.ac.in; dishashaw2565@gmail.com}

\subjclass[2020]{47A35 $($Primary$)$; 
 46L52, 46L51, 46L10 $($Secondary$)$ }

\keywords{Noncommutative ergodic theory, 
maximal inequalities, modulated $(C,\alpha)$-ergodic averages, 
Lamperti operators, noncommutative $L_p$-spaces}

\begin{abstract}
Let $\M$ be a semifinite von Neumann algebra equipped with a faithful normal semifinite trace $\tau$.
In this paper, we study weighted $(C,\alpha)$-ergodic averages associated with two classes of positive operators on $L_p(\M)$ introduced by Hong, Ray, and Wang \cite{HRW23}: the strong operator closure of the convex hull of all positive Lamperti contractions, and the class of all positive power-bounded doubly Lamperti operators on $L_p(\M)$. For $\alpha>0$ and $1<p<\infty$ satisfying $p>\max\{q^\prime/\alpha, q^\prime\}$, we establish a strong-type $(p,p)$ maximal inequality for the corresponding weighted $(C,\alpha)$-ergodic averages, where $q^\prime$ denotes the conjugate exponent of $q$. We also establish a column-space maximal inequality in $L_p(\M;\ell_\infty^c)$ whenever $p>\max\{2q^\prime/\alpha, 2q^\prime\}$. Furthermore, for both operator classes, we establish strong-type $(p,p)$ and column-space maximal inequalities in $L_p(\M;\ell_\infty^c)$ for the operator-valued weighted $(C,\alpha)$-ergodic averages introduced in \cite{CDS26}, under the same respective conditions on $\alpha$ and $p$ as above.
\end{abstract}

\maketitle

\section{Introduction}
Let $\M$ be a semifinite von Neumann algebra equipped with a faithful normal semifinite trace $\tau$. 
For $1\leq p<\infty$, let $L_p(\M)$ denote the 
noncommutative $L_p$-space associated with $(\M,\tau)$. 
The study of ergodic theorems in the noncommutative setting was 
initiated by Lance \cite{La76}, who established a pointwise 
ergodic theorem for automorphisms on von Neumann algebras 
preserving states. Subsequently, Yeadon \cite{Ye77} proved 
bilaterally almost uniform convergence in noncommutative 
$L_1$-spaces by introducing a weak type $(1,1)$ inequality 
associated with a Dunford-Schwartz operator on semifinite von Neumann algebras. It was the first fundamental 
development towards maximal inequality $($weak type$)$ in a 
noncommutative setting. Later, Junge and Xu \cite{JX07}  
established strong-type $(p,p)$ maximal inequalities, 
by extending the results of Yeadon \cite{Ye77} to almost 
all other noncommutative $L_p$-spaces via their celebrated 
theory on noncommutative maximal functions. In particular, for a positive Dunford-Schwartz operator $T$ and $1<p<\infty$, they proved that
\begin{align*}
\norm{\left(\frac{1}{n+1}\sum_{k=0}^{n} T^k x\right)_{n\geq 0}}_{L_p(\M;\ell_\infty)} 
\leq C_p\norm{x}_p ,\qquad x\in L_p(\M),  
\end{align*}
where $C_p$ is a constant depending only on $p$.
These maximal ergodic inequalities
provided a powerful framework for establishing individual $($point wise$)$ ergodic theorems in the noncommutative setting. Consequently, the maximal ergodic inequalities of Junge and Xu \cite{JX07} have become a fundamental tool in the development of noncommutative ergodic theory. Since then, the theory has developed along two largely independent directions:
extending the class of operators for which maximal inequalities hold, and the other enlarges the class of averaging kernels to define ergodic averages.

In the first direction, Hong, Ray, and Wang \cite{HRW23} 
developed a structural theory of Lamperti operators on 
noncommutative $L_p$-spaces and established a 
noncommutative maximal inequality for Ces\`aro averages 
beyond the setting of positive Dunford-Schwartz operators, 
namely, Lamperti contractions and power-bounded Lamperti 
operators. In the other direction, Hong, Jing, and Zhang \cite{HJZ26} established maximal inequalities for modulated 
$(C,\alpha)$-ergodic averages associated with positive 
Dunford-Schwartz operators on noncommutative $L_p$-spaces. 
Their results extend the class of averaging kernels 
considered in the classical Ces\`aro ergodic framework and 
provide a systematic approach to weighted noncommutative 
maximal inequalities associated with positive 
Dunford-Schwartz operators on noncommutative $L_p$-spaces. For further developments in these two directions, we refer
the interested reader to \cite{HLW21, HLX24, HS18} and the references cited therein.

These two developments above have so far been pursued separately. The results of \cite{HRW23} go beyond Dunford-Schwartz operators, but only for the Ces\`aro averages.
However, the results of \cite{HJZ26} cover weighted $(C,\alpha)$-averages for Dunford-Schwartz operators only. This suggests the following question: 
\begin{ques}\label{Ques:BeyondDS}
Do the weighted $(C,\alpha)$-maximal inequalities remain valid for the positive Lamperti operators considered by Hong, Ray, and Wang \cite{HRW23}? In other words, can these inequalities be extended from positive Dunford-Schwartz operators to broader classes of positive operators, such as Lamperti operators?
\end{ques}

In this paper, we answer this question affirmatively. To formulate our results, for $1<p<\infty$, let $T$ be a Lamperti operator on $L_p(\M)$.
For $\alpha>0$ and $1\leq q< \infty$, we define the von Neumann algebra valued weighted class $W_{q}^\alpha(\M)$ as collection of all sequences of operators $\mathbf{b}=\{b_k\}_{k\geq 0}\subseteq \M$ with the seminorm
\begin{align*}
\norm{\mathbf{b}}_{W_{q}^\alpha(\M)}   =\left(\limsup_{n\rightarrow\infty} \frac{1}{A_n^\alpha}\sum_{k=0}^n\, A_{n-k}^{\alpha-1} \, \norm{b_k}_\infty^q \right)^\frac{1}{q}<\infty,
\end{align*}
where $(C,\alpha)$-coefficients $A_n^\alpha$ are given by
\begin{align*}
A_0^\alpha=A_n^0=1 \quad\text{ and }\quad A_n^\alpha=\dfrac{(\alpha+1)\cdots (\alpha+n)}{n!}, \quad\quad \alpha>-1, \quad n\geq 0.    
\end{align*}
When $q=\infty$, we use the convention that $W_{\infty}^\alpha(\M)=\ell_\infty(\M)$ equipped with the standard norm.
We also denote 
\begin{align*}
\abs{w}_q^\alpha
:=\sup_{n\geq 0} \left( \frac{1}{A_n^\alpha}\sum_{k=0}^n\, A_{n-k}^{\alpha-1} \, \abs{w_k}^q \right)^\frac{1}{q}<\infty, \qquad \text{ for }\quad\mathbf{w}=\{w_k\}\in W_q^\alpha(\mathbb{C}).
\end{align*}
Given a complex sequence $\mathbf{w}=\{w_k\}_{k\geq 0}$, two sequences of operators $\mathbf{b}=\{b_k\}_{k\geq 0}\subseteq \M$ and $\mathbf{d}=\{d_k\}_{k\geq 0}\subseteq \M$, we consider the following modulated weighted averages:
\begin{align}\label{Eq:ModulatedWeightedAverageForLamperti}
&M_n(\mathbf{b}, \mathbf{d}, \mathbf{w}, T, \alpha) x
=\frac{1}{A_n^\alpha}\sum_{k=0}^n\, A_{n-k}^{\alpha-1} \,  w_k T^k(b_k x d_k),  \quad x\in L_p(\M).  
\end{align}

\subsection{Main Results}
We now state the main results of this paper, which extend the maximal inequalities framework of Hong, Jing, and Zhang \cite{HJZ26} to the broader class of operators arising from the Lamperti framework developed by Hong, Ray, and Wang \cite{HRW23}. More precisely, we establish the maximal inequality by extending the result of  \cite{HJZ26} from positive Dunford-Schwartz operators to a larger class of operators, namely the convex hull of positive Lamperti contractions, and also for the power-bounded doubly Lamperti operators. Thus, we answer the Question \ref{Ques:BeyondDS} raised above affirmatively in our first main result as follows.

\begin{thm}\label{Thm:MaximalInequalityForPositiveLamperti}
Let $\alpha>0$, $1< q\leq\infty$ and $\mathbf{w}\in W_{q}^\alpha$. Let $q^\prime$ be the conjugate index of $q$ and $\max \{\frac{q^\prime}{\alpha}, q^\prime\}<p<\infty$. Suppose $T:L_p(\M)\longrightarrow L_p(\M)$ such that $T\in\mathcal{LC}_p$, where
\begin{align*}
 \mathcal{LC}_p=\overline{\text{conv}}^{s.o.t.}\left\{ S:L_p(\M)\longrightarrow L_p(\M): S\text{ is a positive Lamperti contraction}\right\}.    
\end{align*}
Then there exists a positive constant $C_{\alpha, p, q}>0$ depends only on the parameters $\alpha, p$ and $q$ such that for every $x\in L_p(\M)$, 
\begin{align}\label{Eq:Maximalinequalitylamperti}
\norm{\left(M_n(\mathbf{1},\mathbf{1},\mathbf{w}, T, \alpha) x\right)_{n\geq 0}}_{L_p(\M; \ell_\infty)}\leq C_{\alpha, p, q}\norm{x}_{p}.
\end{align}
\end{thm}

In the commutative setting, Akcoglu's theorem gives the same maximal inequality for standard Cesàro averages and for every positive contraction on $L_p$-spaces. Whether this
holds for $L_p(\M)$ is a well-known open problem, recorded in \cite[Question 1.1]{HRW23}, and the difficulties lie in its structure. Akcoglu's proof \cite{Ak75} relies on dilating
the contraction to an isometry, and later Junge and Le Merdy \cite{JL07} showed that no reasonable analog of this dilation theorem exists in the noncommutative
setting. Therefore, a direct transcription of the classical proof is not available. 

Recently, Hong, Ray, and Wang \cite{HRW23} made substantial progress on this problem by establishing maximal inequalities for a broader class of positive operators on noncommutative $L_p$-spaces. In this connection, our result extends their framework to the case of modulated $(C,\alpha)$-ergodic averages. In particular, taking $\alpha=1$ and $\mathbf{w}=\mathbf{1}$ in our maximal inequality recovers the result of \cite[Theorem 1.3]{HRW23}. While preparing this article, the authors came to know of the recent work \cite{GHR26}, which provides an affirmative answer to \cite[Question 1.1]{HRW23}.

Note that Theorem \ref{Thm:MaximalInequalityForPositiveLamperti}
applies only to contractive operators, and hence it is natural to ask whether a similar maximal inequality holds for power-bounded Lamperti operators. We address this question in the following result.

\begin{thm}\label{Thm:PowerBounded}
Let $1<p<\infty$, and let $p^\prime$ be the conjugate index of $p$. Let $\alpha>0$, $1<q\leq\infty$, $\mathbf{w}\in W_q^\alpha$, and assume $\max\{q^\prime/\alpha,q^\prime\}<p<\infty$, where $q^\prime$ is the conjugate index of $q$. Let $\M$ be a finite von Neumann algebra equipped with a faithful normal tracial state $\tau$. Suppose $T:L_p(\M)\longrightarrow L_p(\M)$ is a positive Lamperti operator such that 
the adjoint $T^* : L_{p^\prime}(\M)\longrightarrow L_{p^\prime}(\M)$ is also a Lamperti operator. Assume that $T$ is a power-bounded operator, that is, 
\begin{align*}
\sup_{n\geq 1}\norm{T^n}_{L_p(\M)\longrightarrow L_p(\M)}=K<\infty.    
\end{align*}
Then we have the following maximal inequality:
\begin{align}\label{Eq:PowerBoundedMaximalINequalitySclar}
\norm{\left(M_n(\mathbf{1}, \mathbf{1}, \mathbf{w}, T, \alpha) x\right)_{ n\geq 0}}_{L_p(\M, \ell_\infty)}
\leq 16 K C_{\alpha, p,q} \norm{x}_p. \end{align}
for all $x\in L_p(\M)$.
\end{thm}

In the noncommutative setting, a stronger form of the maximal inequality can be formulated in the column space $L_p(\M;\ell_\infty^c)$, and it is particularly important, since in the framework developed by Junge and Xu \cite{JX07}, the column maximal inequality provides a key tool for establishing almost uniform convergence, whereas the usual maximal inequality yields bilateral almost uniform convergence. Our next main result establishes the column maximal inequality for $p>2$.

\begin{thm}\label{Thm:ColumnCSS}
Let $\alpha>0$, $1<q\leq\infty$, and $\max\{2q^\prime/\alpha,\, 2q^\prime\}<p<\infty$, where $q^\prime$ is the conjugate index of $q$, and let $\mathbf{w}\in W_q^\alpha$.
Suppose $T \in \mathcal{LCC}_p$, that is 
\begin{align*}
 \mathcal{LCC}_p
=\overline{\text{conv}}^{s.o.t.}\left\{S: L_p(\M) \to L_p(\M) : S\,\, \text{is positive, completely Lamperti contraction }  \right\}.
\end{align*}
Then
\begin{align}\label{Eq:ColumnMaximalInequalityScalar2}
\norm{\big(M_n(\mathbf{1},\mathbf{1},\mathbf{w},T,\alpha)x\big)_{n\geq 0}}_{L_p(\M;\ell^c_\infty)}
\leq 16 \sqrt{\abs{w}_q^\alpha C_{\alpha,\frac{p}{2},q}}\norm{x}_p ,
\qquad x\in L_p(\M).
\end{align}
\end{thm}

\begin{thm}\label{Thm:PowerBoundedcolumnspace}
Let $\M$ be a finite von Neumann algebra equipped with a faithful normal tracial state $\tau$. Let $\alpha>0$, $1<q\leq\infty$, and $\max\{2q^\prime/\alpha,\, 2q^\prime\}<p<\infty$, where $q^\prime$ is the conjugate index of $q$, and let $\mathbf{w}\in W_q^\alpha$. Suppose that $T\colon L_p(\M)\rightarrow L_p(\M)$ is a positive completely Lamperti operator whose adjoint $T^*\colon L_{p^\prime}(\M)\rightarrow L_{p^\prime}(\M)$ is also Lamperti, and that $T$ is power-bounded with
\begin{align*}
K:=\sup_{n\geq 1}\norm{T^n}_{L_p(\M)\rightarrow L_p(\M)}<\infty .
\end{align*}
Then for all $x\in L_p(\M)$,
\begin{align}\label{Eq:MaximalForPowerBounded}
\norm{\left(M_n(\mathbf{1},\mathbf{1},\mathbf{w},T,\alpha)\,x\right)_{n\geq 0}}_{L_p(\M;\,\ell_\infty^c)}
\leq 16 K\sqrt{\abs{w}_{q}^\alpha C_{\alpha,\frac{p}{2},q}}\,\norm{x}_p .
\end{align}
\end{thm}

Finally, by adapting the technique developed in \cite{CDS26}, we establish strong-type and column-space maximal inequalities for $(C,\alpha)$-ergodic averages with center-valued weights,
assuming that at least one weight sequence is bounded. The following result applies to operators in $\mathcal{LC}_p$ and positive power-bounded doubly Lamperti operators, and recovers Theorems
\ref{Thm:MaximalInequalityForPositiveLamperti} --
\ref{Thm:PowerBoundedcolumnspace} as special cases for suitable choices of the weights.

\begin{thm}\label{Thm:MaximalInequalityForLampertiVectorWeightedSequenceSpace}
Let $\alpha>0$, $1<q\leq\infty$, and let $q^\prime$ be the
conjugate exponent of $q$. Let $\mathbf{b}=\{b_k\}_{k\geq 0}$ and $\mathbf{d}=\{d_k\}_{k\geq 0}$ belong to $W_q^{\alpha}(\mathcal{Z}(\M))$,
with at least one of these sequences is bounded.
Then the following statements hold:
\begin{enumerate}
\item [$(i)$] Let $1\leq \max\{q^\prime/\alpha,q^\prime\}<p<\infty$. Suppose that 
\begin{enumerate}
    \item[$(a)$] $T\in\mathcal{LC}_p$; or
    \item[$(b)$] $T$ is a positive power-bounded doubly
    Lamperti operator on $L_p(\M)$ with
\begin{align*}
    K=\sup_{n\geq 1}\norm{T^n}_{L_p(\M)\rightarrow L_p(\M)}<\infty.
\end{align*}
\end{enumerate}
Set $C_T=24$ in case $(a)$ and $C_T=24K$
in case $(b)$. Then, for every $x\in L_p(\M)$, we have
\begin{align*}
\norm{\left(
M_n(\mathbf{b},\mathbf{d},\mathbf{1},T,\alpha)x
\right)_{n\geq 0}}_{L_p(\M;\ell_\infty)}
&\leq C_T C_{\alpha,p,q}\norm{x}_p.
\end{align*}
\item[$(ii)$] Let $2\leq \max\{2q^\prime/\alpha,2q^\prime\} < p < \infty$ and $\mathbf{w} =(\norm{b_k d_k}_\infty)_{k\geq 0}$. Suppose that
\begin{enumerate}
    \item[$(a)$] $T\in\mathcal{LCC}_p$; or
    \item[$(b)$] $T$ is a positive, completely
    Lamperti operator whose adjoint $T^*$ is also Lamperti and $T$ is power bounded on $L_p(\M)$ with
\begin{align*}
    K=\sup_{n\geq 1}\norm{T^n}_{L_p(\M)\rightarrow L_p(\M)}<\infty.
\end{align*}
\end{enumerate} 
Set $C_T=24$ in case $(a)$ and $C_T=24K$
in case $(b)$. Then, for every $x\in L_p(\M)$, we have
\begin{align*}
\norm{\left(
M_n(\mathbf{b},\mathbf{d},\mathbf{1},T,\alpha)x
\right)_{n\geq 0}}_{L_p(\M;\ell_\infty^c)}
&\leq C_T \sqrt{|w|_q^\alpha C_{\alpha,\frac{p}{2},q}}\norm{x}_p.
\end{align*}
\end{enumerate}
\end{thm}

\subsection{Methodology and Novelty of Our Work}\label{SubSec:MethodLamperti}

\begin{itemize}
    \item We adapt the transference principle approach of \cite{HRW23} to scalar-weighted $(C,\alpha)$-ergodic averages. This
    allows us to establish maximal inequalities for operators in
    the strong operator closure of the convex hull of positive
    Lamperti contractions, and for positive power-bounded doubly
    Lamperti operators for $p>\max\{q^\prime/\alpha,q^\prime\}$, where $q^\prime$ denotes the conjugate exponent of $q$.

    \item In addition to the strong-type $(p,p)$ maximal inequality, we
    establish column-space maximal inequalities in
    $L_p(\M;\ell_\infty^c)$. These estimates require a separate argument and hold whenever
    $p>\max\{2q^\prime/\alpha,2q^\prime\}$.

    \item We further adapt the techniques developed in \cite{CDS26} to deal with operator-valued weighted $(C,\alpha)$-ergodic averages. This yields strong-type and column-space maximal inequalities for both the aforesaid operator classes under the same respective conditions on $\alpha$ and $p$ as above.

    \item \textbf{Extension to Lamperti operator classes.}
    We extend the scalar weighted $(C,\alpha)$-maximal inequality framework of Hong, Jing, and Zhang \cite{HJZ26} from positive
    Dunford-Schwartz operators to operators in the strong operator closure of the convex hull of positive Lamperti contractions. We also establish these inequalities for positive power-bounded doubly Lamperti operators, extending the scope of the results beyond the contractive setting.

    \item \textbf{Column-space maximal inequalities.}
We establish maximal inequalities in $L_p(\M;\ell_\infty^c)$,
along with the strong-type $(p,p)$ maximal inequality. The strong-type maximal inequality hold whenever $p>\max\{q^\prime/\alpha,q^\prime\}$, whereas the column-space maximal inequality hold whenever
$p>\max\{2q^\prime/\alpha,2q^\prime\}$. These column-space maximal inequalities appear to be new even for standard Ces\`aro ergodic averages, as they were not established in \cite{HRW23}.

    \item \textbf{Operator-valued weights.}
    For both aforesaid operator classes, we establish strong-type and
    column-space maximal inequalities for the operator-valued weighted $(C,\alpha)$-ergodic averages. These results (Theorem \ref{Thm:MaximalInequalityForLampertiVectorWeightedSequenceSpace}) recover the corresponding
    scalar-weighted maximal inequalities in Theorems \ref{Thm:MaximalInequalityForPositiveLamperti}, \ref{Thm:PowerBounded}, \ref{Thm:ColumnCSS} and \ref{Thm:PowerBoundedcolumnspace}    
    as special cases. These results (Theorems \ref{Thm:MaximalInequalityForLampertiVectorWeightedSequenceSpace}) extend the operator-valued weighted $(C,\alpha)$ framework of \cite{CDS26} and the scalar-weighted
framework of \cite{HJZ26} beyond the Dunford-Schwartz setting,
while extending the standard Ces\`aro ergodic averages
of \cite{HRW23} to averages with the more general
$(C,\alpha)$ coefficients $A_n^\alpha$; thus, extending the class of averaging kernels.
\end{itemize}

\subsection{Outline}
The rest of the paper is organized as follows.
In Section \ref{Sec:Prelininaries}, we describe the preliminaries that are required for this paper.
In Section \ref{Sec:MaximalInequalityScalarCase}, we study the ergodic averages in Eq. \eqref{Eq:ModulatedWeightedAverageForLamperti} with $\mathbf{b}=\mathbf{d}=\mathbf{1}$ and $\mathbf{w}\in W_q^\alpha$. Following the techniques of \cite{HRW23}, we first establish maximal inequalities for the modulated $(C,\alpha)$-ergodic averages associated with operators in the strong operator closure of the convex hull of positive Lamperti contractions (Theorem \ref{Thm:MaximalInequalityForPositiveLamperti}). In Theorem \ref{Thm:PowerBounded}, we prove similar maximal inequalities for positive power-bounded doubly Lamperti operators. In Section \ref{Sec:ColumnSpaceMaximalInequality}, we establish the corresponding column-space maximal inequalities (Theorems \ref{Thm:ColumnCSS} and \ref{Thm:PowerBoundedcolumnspace}). Finally, in Section \ref{Sec:MaximalInequalityOperatorValued}, we deal with vector-valued (centered-valued) weighted ergodic averages. In Theorem \ref{Thm:MaximalInequalityForLampertiVectorWeightedSequenceSpace}, we establish maximal inequalities for vector-valued (centered-valued) weighted ergodic averages associated with operators in the strong operator closure of the convex hull of positive Lamperti contractions and power-bounded Lamperti operators.

\section{Preliminaries}\label{Sec:Prelininaries}
In this section, we recall some preliminaries on noncommutative $L_p$-spaces, vector-valued noncommutative $L_p$-spaces, Dunford-Schwartz operators, Lamperti operators,  weighted $(C,\alpha)$-ergodic averages, which will 
be used throughout this article. Unless otherwise stated, $\M\subseteq \mathbf{B}(\mathcal{H})$ denotes a semifinite von Neumann algebra with separable predual and $\tau$ denotes a faithful normal semifinite $($f.n.s. in short$)$ trace on $\M$. Let $\mathcal{P}(\M)$ denote the set of all projections in $\M$. We also denote $\M_+$ and $\M_{s.a.}$ to be the positive part and self-adjoint part of $\M$, respectively. The operator norm on $\M$ is denoted by $\norm{\cdot}$. For more details, see \cite{SZ19, Ta02, Ta03}.

\subsection{Noncommutative $L_p$-spaces}\label{SubSec:NCOrlicz}

In this section, we briefly recall the noncommutative $L_p$-spaces associated with $(\M,\tau)$. For further details, see \cite{Hi21, FK86}.

A closed densely defined operator $a$ affiliated with $\M$ $($denoted by $a\eta \M)$ is said to be $\tau$-measurable if, for any $\delta>0$, there exists a projection $e\in\mathcal{P}(\M)$
such that
\begin{align*}
 \tau(e^\perp)\leq \delta
 \qquad\text{and}\qquad \norm{ae}_\infty<\infty.
\end{align*}
Let $L_0(\M)$ denote the space of all  $\tau$-measurable operators associated with the pair $(\M,\tau)$. Denote $L_0(\M)_+$ to be the positive cone of $L_0(\M)$. Then $\tau$ can be naturally extended
from $\M_+$ to $L_0(\M)_+$ by setting: 
\begin{align*}
\tau(x)=\int_{0}^{\infty} \lambda\,\, d\tau(e_\lambda), \quad \quad x\in L_0(\M)_+,
\end{align*}
where $x=\int_{0}^{\infty} \lambda \,\,d e_\lambda$ denotes the spectral decomposition of $x$. For $x\in L_0(\M)$, let $\abs{x}$ denote the absolute value of $x$.
For $0< p<\infty$, the noncommutative $L_p$-space $L_p(\M)$ associated with the pair $(\M,\tau)$ is defined by
\begin{align*}
L_p(\M)=\left\{x\in L_0(\M): \norm{x}_p:=\tau(\abs{x}^p)^{1/p}<\infty\right\}.
\end{align*}
For $p=\infty$, set $L_\infty(\M):=\M$ and $\norm{\cdot}_\infty:=\norm{\cdot}$. For $0<p<1$, the noncommutative $L_p$-space $L_p(\M)$, equipped with the quasi-norm $\norm{\cdot}_p$, is a quasi-Banach space, whereas for $1\leq p\leq\infty$, it is a Banach space. Moreover, for $1\leq p<\infty$, $\M\cap L_p(\M)$ is dense in $ L_p(\M)$ with respect to  $\norm{\cdot}_{p}$. To avoid ambiguity, we write
$L_p(\M,\tau)$ instead of $L_p(\M)$ whenever the trace
needs to be specified.

\noindent For an element $x\in L_0(\M)$ and $t>0$,  the $(t$-th$)$ generalized $s$-number $\mu_t(x)$ is defined by 
\begin{align*}
\mu_t(x)=\inf\left\{s>0:\tau(e_{(s,\infty)}(\abs{x}))\leq t\right\},
\end{align*}
where $e_{(s,\infty)}(\abs{x})$ is the spectral projection of $\abs{x}$ corresponding to the interval $(s,\infty)$. It is known $($see, e.g., \cite[Proposition 4.20]{Hi21}$)$ that, for every $x\in L_0(\M)_+$ and for every continuous non-decreasing function $f:[0,\infty)\rightarrow [0,\infty)$ with $f(0)=0$, one has
\begin{align*}
\tau(f(x))=\int_{0}^{\infty}\,f\left(\mu_t(x)\right)\, dt.
\end{align*}

For $x\in L_0(\M)$, let $s(x)$ denote the support projection of $x$. We define 
\begin{align*}
\mathcal{S}(\M)
=\text{span}\{x\in\M_+: \tau(s(x))<\infty\}
\end{align*}
A projection $e\in\mathcal{P}(\M)$ is said to be $\tau$-finite if $\tau(e)<\infty$ or equivalently, if $e\in\mathcal{S}(\M)$. Note that, for $1\leq p<\infty$, $\mathcal{S}(\M)$ is dense in $L_p(\M)$with respect to the $L_p$-norm.

\subsection{Vector-valued noncommutative $L_p$-spaces}
We now briefly recall the vector-valued noncommutative $L_p$-spaces and some of their basic properties. These spaces provide a natural framework for formulating and studying maximal inequalities in the noncommutative setting. In particular, the space $L_p(\M;\ell_\infty)$ allows one to give a precise meaning to the noncommutative analog of the maximal quantity $\sup_{n\geq 0} \abs{x_n}$ for a sequence of operators $(x_n)_{n\geq 0}$. Since a pointwise supremum of operators is not available in general, such maximal quantities are described through suitable factorizations, which will be described below. We refer \cite{Pi98, JX07, Mu03, Ju02} for details.

For $1\leq p<\infty$, let $L_p(\M; \ell_\infty)$ be the space of all sequences $x=(x_n)_{n\geq 0}\subseteq L_p(\M)$ which admit the following factorization: there are $a,b\in L_{2p}(\M)$ and a bounded sequence $y=(y_n)_{n\geq 0}\subseteq \M$ such that $x_n=ay_n b$ for $n\geq 0$. Note that this factorization is not unique. 
For $x=(x_n)_{n\geq 0}\in L_p(\M; \ell_\infty)$, denote
\begin{align*}
\norm{x}_{L_p(\M;\ell_\infty)}=\inf\left\{\norm{a}_{2p}\sup_{n\geq 0}\norm{y_n}_{\infty} \norm{b}_{2p}: x_n=ay_n b,\,\, a,b\in L_{2p}(\M), y_n\in \M,\,\,\forall n\geq 0\right\},
\end{align*}
where the infimum is taken over all factorizations of $x$ defined above. On the other hand, for $p = \infty$ the space $L_p(\M; \ell_\infty)$ consists of all bounded sequences $x = (x_n)_{n\geq 0}\subset \M$ equipped with the supremum norm $\norm{x}_{L_p(\M; \ell_\infty)} = \sup_{n\geq 0 }\norm{x_n}_{\infty}$   
Then $L_p(\M; \ell_\infty)$ equipped with the norm $\norm{\cdot}_{L_p(\M;\ell_\infty)}$, is a Banach space. We also denote
\begin{align*}
\norm{{\underset{n\geq 0}{{\sup}^{+}}} x_n}_p
:=\norm{(x_n)_{n\geq 0}}_{L_p(\M;\ell_\infty)}=\norm{x}_{L_p(\M;\ell_\infty)},
\end{align*}
and use these notations interchangeably throughout the paper.
Let $x=(x_n)_{n\geq 0}\subseteq L_p(\mathcal{M})_+$ be a positive sequence. Then $x\in L_p(\M;\ell_\infty)$ if and only if there exists $a\in L_p(\M)_+$ such that $x_n\leq a$ for all $n$, and 
\begin{align*}
\norm{x}_{L_p(\M;\ell_\infty)}=\inf\left\{\norm{a}_{p}: \,\,\, x_n\leq a, \forall n\geq 0, \,\,a\in L_p(\M)_+\right\}.
\end{align*}
In particular, if $0\leq x_n\leq y_n$, for all $n\geq 0$, then $\norm{(x_n)_{n\geq 0}}_{L_p(\M,\ell_\infty)}\leq \norm{(y_n)_{n\geq 0}}_{L_p(\M,\ell_\infty)}$. This monotonicity will be used later.

Let $L_p(\M;\ell_\infty^{n+1})$ denote the subspace of $L_p(\M;\ell_\infty)$ consisting of all sequences $x=(x_k)_{k\geq 0}$ such that $x_k=0$ for all $k>n$. We now recall the following result of Junge and Xu \cite[Proposition 2.1]{JX07}. For a sequence $x=(x_k)_{k\geq 0}\subseteq L_p(\M)$, we have $x\in L_p(\M;\ell_\infty)$ if and only if
\begin{align}\label{Eq:FiniteSupInfinite}
\norm{{\underset{k\geq 0}{{\sup}^{+}}} \, x_k}_p =\sup_{n\geq 0}\norm{{\underset{0\leq k\leq n}{{\sup}^{+}}} \, x_k}_p<\infty.   
\end{align}

For $2\leq p < \infty$, the column space $L_p(\M;\ell^c_\infty)$ consists of all sequences $x = (x_n)_{n\geq 0} \subseteq L_p(\M)$ which admit the following factorization : there exists an element $a \in L_p(\M)$ and a bounded sequence $y = (y_n)_{n \geq 0} \subseteq \M$ such that $x_n = y_na$ for $n \geq 0$. The space $L_p(\M;\ell^c_\infty)$ is equipped with the norm
\begin{align*}
\norm{x}_{L_p(\M;\ell^c_\infty)} 
= \inf \{\norm{a}_{p}\sup_{n \geq 0}\norm{y_n}_{\infty} : x_n = y_na, a \in L_p(\M), y_n \in \M, \forall n \geq 0\},
\end{align*}
where the infimum is taken over all such factorizations of $x$ as above. Moreover, $\left(L_p(\M;\ell^c_\infty), \norm{\cdot}_{L_p(\M;\ell^c_\infty)}\right)$ is a Banach space.  Furthermore, for $2\leq p < \infty$, we have
\begin{align*}
\norm{(x_n)_{n \geq 0}}_{L_p(\M;\ell^c_\infty)}^2 = \norm{(x_n^*x_n)_{n \geq 0}}_{L_{\frac{p}{2}}(\M;\ell_\infty)}.
\end{align*}

\subsection{The $(C,\alpha)$-coefficients and weight class}
In this section, we discuss on $(C,\alpha)$-coefficients $A_n^\alpha$ for $\alpha>-1$. More details can be found in \cite{Yo20}.

The $(C,\alpha)$-coefficients $A_n^\alpha$ for $\alpha>-1$ are given by
\begin{align*}
(1-z)^{-\alpha-1}
=\sum_{n=0}^{\infty}A_n^\alpha z^n,
\qquad 0<z<1.
\end{align*}
Equivalently, for $\alpha>-1$ and $n\in\mathbb{N}$, 
\begin{align*}
A_n^{\alpha}
=\binom{n+\alpha}{n} =\frac{(\alpha+1)\cdots(\alpha+n)}{n!}= \frac{\Gamma(n+\alpha+1)}{\Gamma(n+1)\Gamma(\alpha+1)},    
\end{align*}
with $A_0^\alpha=1$. Moreover, for $\alpha>-1$ and $n\in\mathbb{N}$,  $A_n^{\alpha}$ has the following properties:
\begin{align}\label{Eq:CalphaCoeffient}
\nonumber A_n^{\alpha} >0, \quad A_0^{\alpha} = A_n^0 = 1,& \quad A_n^{\alpha-1}=A_{n}^\alpha-A_{n-1}^\alpha, 
\quad A_n^{\alpha} = \sum_{k=0}^n A_{n-k}^{\alpha-1}, \\
& \lim_{n\rightarrow\infty}A_n^\alpha\frac{\Gamma(\alpha+1)}{n^\alpha}=1.
\end{align}
For $\alpha>0$, $A_n^{\alpha}$ is increasing with respect to $n$.
Moreover, 
\begin{align}\label{Eq:AnalphaInequality}
\frac{n^\alpha}{\Gamma(\alpha+1)} \leq A_n^\alpha \lesssim_{\alpha} (n+1)^\alpha.
\end{align}
If $-1<\alpha<0$, then $A_n^{\alpha}$ is decreasing with respect to $n$. Furthermore,  
\begin{align*}
 \frac{(n+1)^{\alpha}}{\Gamma(\alpha+1)}\leq A_n^\alpha\leq \frac{n^\alpha}{\Gamma(\alpha+1)}.    
\end{align*}

Let us now recall $\M$-valued weighted classes for $(C,\alpha)$-ergodic averages and their properties. For details, see \cite[\S 4]{CDS26}.
\begin{defn}[Weight Classes]\label{Defn:WelytypeSpace}
Let $\alpha>0$ and $1\leq q\leq \infty$. For $\mathbf{b}=(b_k)_{k\geq 0}\subseteq \M$, we set
\begin{align*}
\norm{\mathbf{b}}_{W_q^\alpha(\M)}
=\begin{cases}
&\left(\limsup_{n\rightarrow\infty} \frac{1}{A_n^\alpha}\sum_{k=0}^n\, A_{n-k}^{\alpha-1} \, \norm{b_k}_\infty^q \right)^\frac{1}{q},\qquad\text{ if }1\leq q<\infty;\\
&\sup_{k\geq 0}\norm{b_k}_\infty, \qquad\qquad\qquad\qquad\qquad\qquad\text{ if }q=\infty.
\end{cases}
\end{align*}
Then the $\M$-valued $W_{q}^\alpha$-space is defined as
\begin{align*}
W_{q}^\alpha(\M)
=\left\{\mathbf{b}=(b_k)_{k\geq 0}\subseteq \M:\norm{\mathbf{b}}_{W_q^\alpha(\M)}
<\infty\right\}.   
\end{align*}
\end{defn}
\noindent Denote $\mathbf{1}=(1)_{k\geq 0}$ to be the sequence consisting of identity operators. We also write $W_{q}^\alpha$ for $W_{q}^\alpha(\mathbb{C})$. For $\mathbf{w}=(w_k)_{k \geq 0} \in W_q^{\alpha}$, 
set $b_k = w_k 1$. Then, $\mathbf{b}=(b_k)_{k \geq 0} \in W_q^{\alpha}(\mathcal{M})$. On the other hand, it is easy to check that
\begin{align*}
\mathbf{b}\in W_{q}^\alpha(\M) \quad \text{ if and only if }\quad    \mathbf{w}:=\{\norm{b_k}_{\infty}\}_{k\geq 0}\in W_q^\alpha. 
\end{align*}
Thus, $W_q^\alpha$ is naturally embedded in $W_q^\alpha(\M)$.

By definition, $W_{\infty}^\alpha(\M)
=\ell_\infty(\M)$ and $\norm{\cdot}_{W_\infty^\alpha(\M)}$ is a norm on $W_{\infty}^\alpha(\M)$. Hence, $W_{\infty}^\alpha(\M)$ is a Banach space with respect to the norm $\norm{\cdot}_{W_\infty^\alpha(\M)}$.
For $1\leq q<\infty$, note that $W_{q}^\alpha(\M)$ is a vector space and  
$\norm{\cdot}_{W_q^\alpha(\M)}$ defines a seminorm on $W_{q}^\alpha(\M)$. 
Moreover, $W_q^\alpha(\M)$ is complete with respect to the topology induced by this seminorm (see, \cite[Theorem 4.4]{CDS26}). 

We shall also use the following inclusion properties:
\begin{enumerate}
\item For every $\alpha>0$, 
\begin{align*}
W_{q_2}^{\alpha}(\mathcal{M}) 
\subset W_{q_1}^{\alpha}(\mathcal{M}), \qquad  1\leq q_1<q_2\leq\infty. 
\end{align*}

\item For every $1\leq q\leq\infty$,
\begin{align*}
W_q^{\alpha_1}(\M)
\subset
W_q^{\alpha_2}(\M),
\qquad
0<\alpha_1<\alpha_2<\infty.
\end{align*}
\end{enumerate}
Set
\begin{align*}
\abs{w}_q^\alpha
:=\sup_{n\geq 0} \left( \frac{1}{A_n^\alpha}\sum_{k=0}^n\, A_{n-k}^{\alpha-1} \, \abs{w_k}^q \right)^\frac{1}{q}<\infty, \qquad \text{ for }\quad\mathbf{w}=\{w_k\}_{k\geq 0}\in W_q^\alpha.
\end{align*}
Note that $\mathbf{w}\in W^\alpha_q$ if and only if $\abs{w}_q^\alpha<\infty$.

\subsection{Dunford-Schwartz and Lamperti Operators}
In this section, we discuss Dunford-Schwartz and Lamperti operators. We begin with the following definition.
\begin{defn}[Dunford-Schwartz operator]
A linear map $T:\M\rightarrow \M$ is said to be a Dunford-Schwartz operator if it satisfies the following two conditions:
\begin{align*}
\norm{Tx}_\infty\leq \norm{x}_\infty, \quad\forall x\in \M\qquad\text{ and }\qquad  \norm{Tx}_1\leq \norm{x}_1,\quad\forall x\in \M\cap L_1(\M).  
\end{align*}
In addition, if $T(x)\geq 0$ for all $x\geq 0$, then $T$ is said to be a positive Dunford-Schwartz operator. 
\end{defn}

Let $1\leq p<\infty$, and let $T$ be a Dunford-Schwartz operator. It is well known that $T$ extends naturally to a contraction on $L_p(\M)$. Moreover, if $T$ is positive, then its extension to $L_p(\M)$ is also positive (see, e.g., \cite{JX07}).

We need several results on Lamperti operators from the recent work of Hong, Ray, and Wang \cite{HRW23}. In the classical setting, modulated $(C,\alpha)$-ergodic averages associated with $k$-Lamperti operators on $L^p$-spaces were studied in \cite{BCF15}. More recently, Hong, Jing, and Zhang \cite{HJZ26} extended the study of modulated ergodic averages to the noncommutative setting and established strong- and weak-type weighted $(C,\alpha)$-maximal ergodic inequalities for positive Dunford--Schwartz operators on noncommutative $L_p$-spaces under suitable conditions on $\alpha$, $p$, and the class of weights in $W_q^\alpha$. Their results extend, in particular, some of the earlier maximal inequalities for modulated ergodic averages, which were obtained by O'Brien. We now recall the definitions and notation that will be needed for our purposes.

\begin{defn}[Lamperti operator]\cite{HRW23}
Let $1\leq p<\infty$. A bounded linear operator $T: L_p(\M)\rightarrow L_p(\M)$ is said to be a Lamperti operator if, for any two $\tau$-finite projections $e,f\in\mathcal{P}(\M)$ such that $ef= fe=0$, we have
\begin{align*}
(Te)^* Tf=Te(Tf)^*=0.  
\end{align*}
\end{defn}
\noindent By \cite[Proposition 3.2]{HRW23}, for $1\leq p<\infty$, a positive operator $T$ on $L_p(\M)$ is Lamperti if and only if for any $x,y\in L_p(\M)_+$ with $xy=0$, we have $Tx Ty=0$. 
\begin{defn}[Doubly Lamperti]
Let $p^\prime$ be the conjugate index of $p$ and $T^*:L_{p^\prime}(\M) \to L_{p^\prime}(\M) $ be the adjoint of $T$. Then $T$ is said to be \textit{Doubly Lamperti} if both $T$ and $T^*$ are Lamperti operators. 
\end{defn}
\begin{defn}[Completely Lamperti]
A linear map $T:L_p(\M)\rightarrow L_p(\M)$ is said to be \textit{completely Lamperti} if the operator $I_n\otimes T :M_n \otimes L_p(\M) \to M_n \otimes L_p(\M) $
is Lamperti for all $n \geq 1$.
\end{defn}

\section{Maximal Inequality for Modulated $(C,\alpha)$-Ergodic Averages with Scalar Weights}
\label{Sec:MaximalInequalityScalarCase}
In this section, we establish strong-type $(p,p)$
maximal inequalities for modulated $(C,\alpha)$-ergodic
averages with scalar weights associated with Lamperti
operators. Our approach is along the lines of \cite{HRW23}. Throughout this section, we use the
following notations.
We denote $\mathbb{N}_0=\mathbb{N}\cup\{0\}$. Set
\begin{align*}
\mathcal{N}:
=\ell_\infty(\N_0)\bar{\otimes}\M\qquad\text{ and }\qquad 
\nu:=\text{(counting measure)}\otimes\tau.
\end{align*}
Then $L_p(\mathcal{N})$ is identified isometrically 
with $L_p(\N_0;L_p(\M))$ for $1\leq p<\infty$. 
We now begin with the following result, which implicitly 
appears in the proof of \cite[Theorem 5.1]{HRW23}.

\begin{lem}\label{Lem:TransferenceLemma}
For $1\leq p<\infty$ and $N\in\mathbb{N}$, let $(F_n)_{0\leq n\leq N}$ be a finite
family in $L_p(\mathcal{N})$. Then the following inequality holds:
\begin{align*}
\sum_{k\geq 0}\norm{\big(F_n(k)\big)_{0\leq n\leq N}}^p_{L_p(\M;\ell_\infty)}
\leq
\norm{\big(F_n\big)_{0\leq n\leq N}}^p_{L_p(\mathcal{N};\ell_\infty)} .
\end{align*}
\end{lem}

\begin{proof}
Fix $\varepsilon>0$. Then choose a factorization $F_n=a G_n b$ with $a,b\in L_{2p}(\mathcal{N})$, $G_n\in\mathcal{N}$ such that
\begin{align}\label{Eq:LpNormTensorInequality}
\norm{a}_{2p}\sup_{0\leq n\leq N} \norm{G_n}_\infty \norm{b}_{2p}
\leq 
\norm{(F_n)_{0\leq n\leq N}}_{L_p(\mathcal{N};\ell_\infty)}+\varepsilon.
\end{align}
By evaluating at each $k$, we have
\begin{align*}
F_n(k)=a(k)G_n(k)b(k),
\end{align*}
with $a(k),b(k)\in L_{2p}(\M)$ and $G_n(k)\in\M$. By definition of the norm $\norm{\cdot}_{L_p(\M;\ell_\infty)}$, we have
\begin{align*}
\norm{(F_n(k))_{0\leq n\leq N}}_{L_p(\M;\ell_\infty)}
\leq
\norm{a(k)}_{2p}\sup_{0\leq n\leq N}\norm{G_n(k)}_\infty\norm{b(k)}_{2p}.
\end{align*}
Consequently, we have
\begin{align*}
\sum_{k\geq 0}\norm{(F_n(k))_{0\leq n\leq N}}_{L_p(\M;\ell_\infty)}^p
\leq &
\sum_{k\geq 0}\norm{a(k)}_{2p}^p\sup_{0\leq n\leq N}\norm{G_n(k)}_\infty^p\norm{b(k)}_{2p}^p\\
\leq & 
\sup_{0\leq n\leq N}\norm{G_n}_\infty^p \sum_{k\geq 0}\norm{a(k)}_{2p}^p\norm{b(k)}_{2p}^p\\
\underset{(\text{H\"older})}{\leq} & 
\sup_{0\leq n\leq N}\norm{G_n}_\infty^p \left(\sum_{k\geq 0}\norm{a(k)}_{2p}^{2p}\right)^{\frac{1}{2}}\left(\sum_{k\geq 0}\norm{b(k)}_{2p}^{2p}\right)^{\frac{1}{2}}\\
\leq & 
\sup_{0\leq n\leq N}\norm{G_n}_\infty^p \norm{a}_{2p}^{p}\norm{b}_{2p}^{p}\\
\leq &
\left(\norm{(F_n)_{0\leq n\leq N}}_{L_p(\mathcal{N};\ell_\infty)}+\varepsilon\right)^p,
\end{align*}
where the last inequality follows from Eq.  \eqref{Eq:LpNormTensorInequality}. Since $\varepsilon>0$ is an arbitrary, by letting $\varepsilon\rightarrow 0$, we have
\begin{align*}
\sum_{k\geq 0}\norm{\big(F_n(k)\big)_{0\leq n\leq N}}^p_{L_p(\M;\ell_\infty)}
\leq
\norm{\big(F_n\big)_{0\leq n\leq N}}^p_{L_p(\mathcal{N};\ell_\infty)} .
\end{align*}
This completes the proof.
\end{proof}

We now recall the following maximal inequality from \cite{CDS26}. In this result, the authors consider a positive Dunford-Schwartz operator on $\M$ and establish a strong-type $(p,p)$ and weak-type $(p,p)$ maximal inequality for modulated $(C,\alpha)$-ergodic averages.

\begin{thm}\cite[Theorem 1.2]{CDS26}\label{Thm:MaximalInequalityForVectorWeightedSequenceSpace}
Let $\alpha >0, 1 \leq q \leq \infty$ and $q^\prime$ be the conjugate of $q$, that is, $\frac{1}{q}+\frac{1}{q^\prime}=1$. Let $T$ be a positive $DS$ operator on $\M$, and
$\mathbf{b}=\{b_k\}_{k\geq 0}$ and $\mathbf{d}=\{d_k\}_{k\geq 0}$ belong to $W_q^{\alpha}(\mathcal{Z}(\M))$ such that atleast one of them is bounded.
Then the following statements hold:
\begin{enumerate}[label=(\roman*)]
\item If $1<q\leq \infty$, then for every $x \in L_p(\mathcal{M})$ with $max\{\frac{q^\prime}{\alpha}, q^\prime\} < p \leq \infty$, there exists a positive constant   $C_{\alpha,p, q}$ depending only on $\alpha, p$ and $q$, such that
\begin{align*}
\norm{\left(M_n(\mathbf{b}, \mathbf{d}, \mathbf{1},T, \alpha)x\right)_{n\geq 0}}_{L_p(\mathcal{M}; \ell_{\infty})} \leq C_{\alpha,p,q}\norm{x}_p.
\end{align*}
Moreover, for $x\in L_p(\mathcal{M})$ with $\max\{\frac{2q^\prime}{\alpha},2q^\prime\}<p\leq\infty$, we have
\begin{align*}
\norm{\left(M_n(\mathbf{b}, \mathbf{d}, \mathbf{1},T, \alpha)x\right)_{n\geq 0}}_{L_p(\mathcal{M}; \ell_{\infty}^c)} \leq \sqrt{C_{\alpha,p,q}}\norm{x}_p.   
\end{align*}

\item Let $\alpha \geq 1$. If $1<q\leq \infty$, then for every $x \in L_p(\mathcal{M})$ with $p = q^\prime$ $($resp. $p=2q^\prime)$ and for 
$\varepsilon>0$, there exists a projection $e \in \mathcal{P}(\M)$ such that
\begin{align*}
 \tau(e^\perp)\leq \frac{16\norm{x}_p^p}{\varepsilon^p} \quad \text{ and }\quad &\sup_{n\geq 0}\norm{e \left(M_n(\mathbf{b},\mathbf{d}, \mathbf{1}, T, \alpha) x\right) e}_\infty
 \leq \varepsilon \\
 (\text{resp.  }&\sup_{n\geq 0}\norm{ \left(M_n(\mathbf{b},\mathbf{d}, \mathbf{1}, T, \alpha) x\right) e}_\infty\lesssim_\alpha \varepsilon).
\end{align*}

\item If $q=1$ and $\alpha\geq 1$, then for every $x \in L_p(\mathcal{M})$ with $p = q^\prime$ $($resp. $p=2q^\prime)$,
the above weak type inequality is replaced by the strong type in $(i)$.
\end{enumerate}
\end{thm}

In particular, let $\mathbf{w}=\{w_k\}_{k\geq 0}\in W_q^\alpha(\mathbb{C})$ be a scalar sequence. By setting 
\begin{align*}
\mathbf{d}
=\mathbf{1}
=\{1\}_{k\geq 0}\subseteq\M
\qquad\text{ and } \qquad \mathbf{b}=\{w_k \,1\}_{k\geq 0}\subseteq \M,   
\end{align*}
the above theorem reduces to \cite[Theorem 1.2]{HJZ26}.

Following \cite{HRW23}, first we prove the maximal ergodic inequality for the modulated $(C,\alpha)$-ergodic averages associated with a positive isometry on $L_p$-spaces. Then, using the dilation technique, we prove our first main result on the maximal ergodic inequality for the modulated $(C,\alpha)$-ergodic averages associated with a Lamperti operator.

\begin{thm}\label{Thm:MaximalInequalityForPositiveIsometry}
Let $1<p<\infty$, $\alpha>0$, $1< q\leq\infty$ with $p>\max\{\frac{q^\prime}{\alpha},q^\prime\}$, where $q^\prime$ be the conjugate of $q$, that is, $\frac{1}{q}+\frac{1}{q^\prime}=1$. Let $\mathbf{w}\in W^\alpha_q$.
Suppose $T:L_p(\M)\longrightarrow L_p(\M)$ is a positive isometry. Then there exists a positive constant $C_{\alpha, p, q}>0$
depends only on the parameters $\alpha, p$ and $q$ such that for every $x\in L_p(\M)$, we have
\begin{align}\label{Eq:MaximalInequalityForIsometry}
\norm{\left(M_n(\mathbf{1},\mathbf{1},\mathbf{w}, T, \alpha) x\right)_{n\geq 0}}_{L_p(\M; \ell_\infty)}\leq C_{\alpha, p, q}\norm{x}_{p}.
\end{align}
\end{thm}

\begin{proof}
Fix $N\geq 1$ and $x\in L_p(\M)$. 
In view of Eq. \eqref{Eq:FiniteSupInfinite}, to establish Eq. \eqref{Eq:MaximalInequalityForIsometry}, it suffices to prove the following estimate:
\begin{align}\label{Eq:MaximalInequalityForIsometry1}
\norm{(M_n(\mathbf{1},\mathbf{1},\mathbf{w}, T, \alpha) x)_{0 \leq n \leq N}}_{L_p(\M;\ell_\infty)}
\leq C_{\alpha, p,q} \norm{x}_p,
\end{align}
for some positive constant $C_{\alpha, p,q}$ independent of $N$.

For the modulated $(C,\alpha)$-averages $M_n(\mathbf{1},\mathbf{1},\mathbf{w}, T, \alpha)$, we define
\begin{align*}
M_n^\prime\left(\mathbf{w},  \alpha\right) 
: L_p\left(\mathbb{N}_0; L_p(\M)\right) \longrightarrow L_p\left(\mathbb{N}_0; L_p(\M)\right), 
\end{align*}
by 
\begin{align*}
\Big(M_n^\prime\left(\mathbf{w},  \alpha\right) f\Big)(k) 
= \frac{1}{A_{n}^\alpha}\sum_{l=0}^n A_{n-l}^{\alpha-1} \,w_l \,f(l+k), \quad f\in L_p\left(\mathbb{N}_0; L_p(\M)\right), \,\,\forall k \in \mathbb{N}_0.
\end{align*}
\noindent Let $(M_n^\prime\left(\mathbf{w},  \alpha\right) f)_{0 \leq n \leq N} \in
L_p\left(\ell_\infty(\mathbb{N}_0)\,\bar{\otimes}\,\M;\ell_\infty\right)$. By Lemma \ref{Lem:TransferenceLemma}, we have
\begin{align}\label{Eq:HigherDimInequality}
\sum_{k \geq 0}
\norm{\left(M_n^\prime\left(\mathbf{w},  \alpha\right) f(k)\right)_{0 \leq n \leq N} }_{L_p(\M;\ell_\infty)}^p
\leq
\norm{\left(M_n^\prime\left(\mathbf{w},  \alpha\right) f\right)_{0 \leq n \leq N}}_{L_p(\ell_\infty(\mathbb{N}_0)\,\bar{\otimes}\,\M;\ell_\infty)}.
\end{align}

For $m\geq 0$, consider the function $f_m\in L_p(\mathcal{N})=L_p(\N_0;L_p(\M))$ defined by 
\begin{align*}
f_m(l) =
\begin{cases}
T^l x, & \text{ if } l \leq m+N, \\
0, & \text{otherwise}.
\end{cases}
\end{align*}
For  $0 \leq k \leq m$ and $0 \leq n \leq N$, observe that
\begin{align}\label{Eq:TkMnx}
T^k M_n(\mathbf{1},\mathbf{1},\mathbf{w}, T, \alpha) x
&= \frac{1}{A_{n}^\alpha}\sum_{l=0}^n A_{n-l}^{\alpha-1} w_l T^{k+l} x \\
\nonumber&= \frac{1}{A_{n}^\alpha}\sum_{l=0}^n A_{n-l}^{\alpha-1} w_l f_m(l+k) \\
\nonumber&= M_n^\prime\left(\mathbf{w},  \alpha\right) f_m(k).
\end{align}
Since $T$ extends to an isometry on $L_p(\M;\ell_\infty)$ by \cite[Proposition 5.3]{HRW23}, 
for every $0 \leq k \leq m$, we have
\begin{align*}
\norm{(M_n(\mathbf{1},\mathbf{1},\mathbf{w}, T, \alpha) x)_{0 \leq n \leq N}}_{L_p(\M;\ell_\infty)}
&=
\norm{(T^k M_n(\mathbf{1},\mathbf{1},\mathbf{w}, T, \alpha) x)_{0 \leq n \leq N}}_{L_p(\M;\ell_\infty)} \\
&=
\norm{M_n^\prime\left(\mathbf{w},  \alpha\right) f_m(k)}_{L_p(\M;\ell_\infty)},
\end{align*}
where the last equality follows from Eq. \eqref{Eq:TkMnx}. Consequently, for any $m \geq 0$, we have 
\begin{align}\label{Eq:InequalityForDialtion}
\nonumber\norm{(M_n(\mathbf{1},\mathbf{1},\mathbf{w}, T, \alpha) x)_{0 \leq n \leq N}}_{L_p(\M;\ell_\infty)}^p
&=
\dfrac{1}{m+1}
\sum_{k=0}^m
\norm{(M_n^\prime\left(\mathbf{w},  \alpha\right) f_m(k))_{0 \leq n \leq N}}_{L_p(\M;\ell_\infty)}^p \\
&\leq
\frac{1}{m+1}
\norm{(M_n^\prime\left(\mathbf{w},  \alpha\right) f_m)_{0 \leq n \leq N}}_{L_p(\mathcal{N};\ell_\infty)}^p ,
\end{align}
where the last inequality follows from Eq. \eqref{Eq:HigherDimInequality}.

Since the map $S:f \mapsto f(\cdot+1)$ is a positive DS operator on
$\mathcal{N}=\ell_\infty(\mathbb{N}_0)\,\bar{\otimes}\,\M$, 
Theorem \ref{Thm:MaximalInequalityForVectorWeightedSequenceSpace} yields that there exists
positive constant $C_{\alpha, p,q}>0$ depending only on $\alpha, p$ and $q$ such that
\begin{align*}
\norm{(M_n^\prime\left(\mathbf{w},  \alpha\right) f_m)_{0 \leq n \leq N}}_{L_p(\mathcal{N};\ell_\infty)}
\leq
C_{\alpha, p,q} \norm{f_m}_p, \qquad \forall f_m\in L_p(\mathcal{N}).
\end{align*}
Consequently, by Eq. \eqref{Eq:InequalityForDialtion}, and the above inequality, we have
\begin{align*}
\norm{(M_n(\mathbf{1},\mathbf{1},\mathbf{w}, T, \alpha) x)_{0 \leq n \leq N}}_{L_p(\M;\ell_\infty)}^p
&\leq \dfrac{C_{\alpha, p,q}^p}{m+1} \norm{f_m}_p^p \\
&= \dfrac{C_{\alpha, p,q}^p}{m+1}
\sum_{l=0}^{m+N} \norm{f_m(l)}_p^p \\
&= \dfrac{C_{\alpha, p,q}^p}{m+1}
\sum_{l=0}^{m+N} \norm{T^l x}_p^p \\
&= \dfrac{C_{\alpha, p,q}^p (m+N+1)}{m+1} \norm{x}_p^p.
\end{align*}
Note that the left-hand side of the above equation is independent of $m$. Thus, by letting $m\rightarrow\infty$, we have 
\begin{align*}
\norm{(M_n(\mathbf{1},\mathbf{1},\mathbf{w}, T, \alpha) x)_{0 \leq n \leq N}}_{L_p(\M;\ell_\infty)}
\leq C_{\alpha, p,q} \norm{x}_p.
\end{align*}
This completes the proof.
\end{proof}

For $1<p<\infty$, let $\mathbb{SS}^+(L_p(\M))$ 
be the collection of all positive Lamperti contractions on $L_p(\M)$ . We denote the $s.o.t.$ closure of the convex hull of all positive Lamperti contractions on $L_p(\M)$ by,
\begin{align*}
\mathcal{LC}_p=\overline{\text{conv}}^{s.o.t.}\left\{ S:L_p(\M)\longrightarrow L_p(\M): S\text{ is a positive Lamperti contraction}\right\}.    
\end{align*}

Let us now recall the definition of $N$-dilation introduced in \cite[Definition 2.3]{HRW23}.
\begin{defn}\label{Defn:Dilation}
Let $N\in\mathbb{N}$ and $1\leq p\leq \infty$. Then for a contraction $T:L_p(\M,\tau)\rightarrow L_p(\M,\tau)$ has an $N$-dilation if there exist a semifinite von Neumann algebra $\mathcal{R}$ with a $f.n.s.$ trace $\gamma$ on $\mathcal{R}$, two contractive linear maps $Q:L_p(\mathcal{R},\gamma)\rightarrow L_p(\M,\tau)$ and $J:L_p(\M,\tau)\rightarrow L_p(\mathcal{R},\gamma)$, and an isometry $U:L_p(\mathcal{R},\gamma)\rightarrow L_p(\mathcal{R},\gamma)$ such that
\begin{align}\label{Eq:DilationPower1}
T^n=QU^n J,\qquad\text{for all }n\in\{0,1,\ldots, N\}. 
\end{align}
\end{defn}

\noindent We also need the following characterization for an $N$-dilation operator that belongs to $\text{conv}(\mathbb{SS}(L_p(\M)))$. 

\begin{prop}\cite[Corollary 4.7]{HRW23}\label{Prop:Ndilation}
Let $1<p<\infty$. If $T\in\text{conv}(\mathbb{SS}(L_p(\M)))$,  then $T$ has an $N$-dilation for all $N\in\mathbb{N}$, that is,
there exist a semifinite von Neumann algebra $\mathcal{R}$ with a $f.n.s.$ trace $\gamma$ , two contractive linear maps $Q:L_p(\mathcal{R},\gamma)\rightarrow L_p(\M,\tau)$ and $J:L_p(\M,\tau)\rightarrow L_p(\mathcal{R},\gamma)$, and an isometry $U:L_p(\mathcal{R},\gamma)\rightarrow L_p(\mathcal{R},\gamma)$ such that
\begin{align}\label{Eq:DilationPower}
T^n=QU^n J,\qquad\text{for all }n\in\{0,1,\ldots, N\}. 
\end{align}
Moreover, if $T$ is positive, then all the above maps $Q,U$ and $J$ can be taken to be positive.
\end{prop}

We begin with a strong-type $(p,p)$ maximal inequality for
scalar-weighted $(C,\alpha)$-ergodic averages. Following
the methods of \cite{HRW23}, we extend the weighted maximal
inequality of \cite{HJZ26} to operators in the strong
operator closure of the convex hull of positive Lamperti
contractions. The following proof (of Theorem \ref{Thm:MaximalInequalityForPositiveLamperti}) establishes this
estimate for $\mathbf{w}\in W_q^\alpha$ whenever
$p>\max\{q^\prime/\alpha,q^\prime\}$.

\begin{proof}[Proof of Theorem \ref{Thm:MaximalInequalityForPositiveLamperti}]
Fix $N\in\mathbb{N}$. In view of Eq. \eqref{Eq:FiniteSupInfinite}, it is enough to show that there exists a positive constant $C_{\alpha, p, q}>0$ depending only on $\alpha, p$ and $q$ such that
\begin{align*}
\norm{\left(M_n(\mathbf{1},\mathbf{1},\mathbf{w}, T, \alpha) x\right)_{0\leq n\leq N}}_{L_p(\M; \ell_\infty^{N+1})}
\leq C_{\alpha, p,q} \norm{x}_p, \quad\forall x\in L_p(\M).
\end{align*}

Since $T\in\mathcal{LC}_p$, there exists a sequence
$(T_j)_{j \geq 0}\subset \operatorname{conv}(\mathbb{SS}^+(L_p(\M)))$
such that $T_j$ converges to $T$ in the strong operator 
topology. By Proposition \ref{Prop:Ndilation}, each $T_j$ admits a dilation: there exist a semifinite von Neumann algebra $\mathcal{R}_j$, two positive contractive linear maps $Q_{N,j}:L_p(\mathcal{R}_j)\rightarrow L_p(\M)$ and $J_{N,j}:L_p(\M)\rightarrow L_{p}(\mathcal{R}_j)$ and a positive isometry $U_{N,j}:L_{p}(\mathcal{R}_j)\rightarrow L_{p}(\mathcal{R}_j)$ such that
\begin{align*}
T_j^n=Q_{N,j} U_{N,j}^n J_{N, j},\qquad  0\leq n\leq N.
\end{align*}

Since $Q_{N,j}$ is a positive contraction,  $Q_{N,j}$ extends to a contraction from $L_{p}(\mathcal{R}_j;\ell_\infty^{N+1})$ to $L_{p}(\M;\ell_\infty^{N+1})$ \cite{JX07}.
Thus, for any $x\in L_p(\M)$, we have 
\begin{align}\label{Eq:ContractionExtendForSum}
\norm{\left(M_n(\mathbf{1},\mathbf{1},\mathbf{w}, T_j, \alpha) x\right)_{0\leq n\leq N}}_{L_p(\M; \ell_\infty^{N+1})}
\leq \norm{\left(M_n(\mathbf{1},\mathbf{1},\mathbf{w}, U_{N,j}, \alpha) J_{N,j}x\right)_{0\leq n\leq N}}_{L_p(\mathcal{R}_j; \ell_\infty^{N+1})}.
\end{align}
Since $U_{N,j}$ is a positive isometry, by Theorem \ref{Thm:MaximalInequalityForPositiveIsometry}, there exists constant $C_{\alpha, p,q}>0$ depending only on the parameter  $\alpha, p$ and $q$ such that 
\begin{align*}
\norm{\left(M_n(\mathbf{1},\mathbf{1},\mathbf{w}, U_{N,j}, \alpha) J_{N,j}x\right)_{0\leq n\leq N}}_{L_p(\mathcal{R}_j; \ell_\infty^{N+1})}    
\leq C_{\alpha, p,q}\norm{J_{N,j}x}_p.
\end{align*}
As $J_{N, j}$ is a contraction from $L_{p}(\M)$ to $L_{p}(\mathcal{R}_j)$, the above inequality becomes
\begin{align}\label{Eq:MaximalInequalityForUj}
\norm{\left(M_n(\mathbf{1},\mathbf{1},\mathbf{w}, U_{N,j}, \alpha) J_{N,j}x\right)_{0\leq n\leq N}}_{L_p(\mathcal{R}_j; \ell_\infty^{N+1})}    
\leq C_{\alpha, p,q}\norm{x}_p.
\end{align}
By Eqs. \eqref{Eq:ContractionExtendForSum} and \eqref{Eq:MaximalInequalityForUj}, it follows that 
\begin{align}\label{Eq:MaximalInequalityForTj}
\norm{\left(M_n(\mathbf{1},\mathbf{1},\mathbf{w}, T_j, \alpha) x\right)_{0\leq n\leq N}}_{L_p(\M; \ell_\infty^{N+1})}
\leq C_{\alpha, p,q} \norm{x}_p.
\end{align}

Finally, for any $x\in L_p(\M)$, we have
\begin{align*}
&\norm{\left(M_n(\mathbf{1},\mathbf{1},\mathbf{w}, T, \alpha) x\right)_{0\leq n\leq N}}_{L_p(\M; \ell_\infty^{N+1})}\\
\leq &\norm{\left(M_n(\mathbf{1},\mathbf{1},\mathbf{w}, T_j, \alpha) x\right)_{0\leq n\leq N}}_{L_p(\M; \ell_\infty^{N+1})}\\
&\qquad \quad + \norm{\left(M_n(\mathbf{1},\mathbf{1},\mathbf{w}, T, \alpha)x-M_n(\mathbf{1},\mathbf{1},\mathbf{w}, T_j, \alpha) x\right)_{0\leq n\leq N}}_{L_p(\M; \ell_\infty^{N+1})}\\
\leq &  C_{\alpha, p,q} \norm{x}_p +\sum_{n=0}^{N} \norm{M_n(\mathbf{1},\mathbf{1},\mathbf{w}, T, \alpha)x-M_n(\mathbf{1}, \mathbf{1},\mathbf{w}, T_j, \alpha) x}_p\\
\leq &  C_{\alpha, p,q} \norm{x}_p +\sum_{n=0}^{N} \frac{1}{A_n^\alpha}\sum_{k=0}^n A_{n-k}^{\alpha-1}w_k\norm{(T^k- T_j^k)x}_p
\end{align*}
Since the left hand side is independent of $j$, by letting $j\rightarrow \infty$, we have
\begin{align*}
\norm{\left(M_n(\mathbf{1},\mathbf{1},\mathbf{w}, T, \alpha) x\right)_{0\leq n\leq N}}_{L_p(\M; \ell_\infty^{N+1})}
\leq C_{\alpha, p,q} \norm{x}_p.
\end{align*}
This completes the proof.
\end{proof}

We need the following theorem for the doubly Lamperti operator.
\begin{thm}\cite[Theorem 6.6]{HRW23}\label{Thm:DoublyLampertiDilation}
Let $\M$ be a finite von Neumann algebra, and let $1<p<\infty$.  Suppose $T:L_p(\M)\rightarrow L_p(\M)$ is a doubly Lamperti operator. Then there exist positive elements $\theta_n\in \M$, $n\geq 0$, and a positive Lamperti contraction $S:L_p(\M)\rightarrow L_p(\M)$ such that $T^n=\theta_n S^n$ for every $n\geq 0$ and $\norm{T^n}_{L_p(\M)\rightarrow L_p(\M)}=\norm{\theta_n}_\infty$.
\end{thm}

The following theorem establishes a strong-type $(p,p)$
maximal inequality for modulated $(C,\alpha)$-ergodic
averages associated with positive power-bounded doubly
Lamperti operators, extending the preceding result
beyond the contractive setting.

\begin{proof}[Proof of Theorem \ref{Thm:PowerBounded}]
To prove Eq. \eqref{Eq:PowerBoundedMaximalINequalitySclar}, it suffices to first establish the estimate in Eq. \eqref{Eq:PowerBoundedMaximalINequalitySclar} for positive
elements of $L_p(\M)$ and nonnegative elements of $W_q^\alpha$.
Thus, let $x\in L_p(\M)_+$ and let
$\mathbf{w}\in W_q^\alpha$ be nonnegative.

Fix $n\in\mathbb{N}$. Since $T$ is doubly power bounded operator, by Theorem \ref{Thm:DoublyLampertiDilation}, there exist a positive element $\theta_n\in \M$ and a positive Lamperti contraction $S$ such that
\begin{align*}
T^n(x)=\theta_n S^n(x), \qquad\forall x\in L_p(\M).    
\end{align*}
Observe that
\begin{align*}
T^n(x)=\theta_n S^n(x)\leq \norm{\theta_n}_{\infty} S^n(x)=\norm{T^n} S^n(x)\leq KS^n(x).    
\end{align*}
Thus, we have
\begin{align*}
M_n(\mathbf{1}, \mathbf{1},\mathbf{w}, T, \alpha) \leq K M_n(\mathbf{1}, \mathbf{1},\mathbf{w}, S, \alpha).   
\end{align*}
Since $S$ is positive Lamperti contraction on $L_p(\M)$, by applying Theorem \ref{Thm:MaximalInequalityForPositiveLamperti} and the above inequality, there exists a positive constant $C_{\alpha, p, q}>0$ depends only on the parameters $\alpha, p$ and $q$ such that 
\begin{align*}
\norm{\left(M_n(\mathbf{1}, \mathbf{1},\mathbf{w}, T, \alpha) x\right)_{ n\geq 0}}_{L_p(\M; \ell_\infty)}
\leq K C_{\alpha, p,q} \norm{x}_p.   
\end{align*}
for all $x\in L_p(\M)_+$.

The general case follows by decomposing $x$ into a linear combination of four positive elements and each weight
into a linear combination of four nonnegative scalars. Indeed, let $x\in L_p(\M)$ and
$\mathbf{w}=\{w_k\}_{k\geq 0}\in W_q^\alpha$. We can write
\begin{align*}
x&=x_1-x_2+i(x_3-x_4),\\
w_k&=w_k^{(1)}-w_k^{(2)}
+i\bigl(w_k^{(3)}-w_k^{(4)}\bigr),
\end{align*}
where $x_i\in L_p(\M)_+$,
$\norm{x_i}_p\leq\norm{x}_p$, and
$0\leq w_k^{(j)}\leq |w_k|$ for $1\leq i,j\leq4$.
In particular,
$\mathbf{w}^{(j)}=\{w_k^{(j)}\}_{k\geq 0}\in W_q^\alpha$.
By linearity, the triangle inequality, and the estimate for positive elements and nonnegative weights, we obtain
\begin{align*}
\norm{\left(
M_n(\mathbf{1},\mathbf{1},\mathbf{w},T,\alpha)x
\right)_{n\geq 0}}_{L_p(\M;\ell_\infty)}
&\leq
\sum_{i=1}^4\sum_{j=1}^4
\norm{\left(
M_n(\mathbf{1},\mathbf{1},\mathbf{w}^{(j)},T,\alpha)x_i
\right)_{n\geq 0}}_{L_p(\M;\ell_\infty)}\\
&\leq 16KC_{\alpha,p,q}\norm{x}_p.
\end{align*}
This completes the proof.
\end{proof}

\section{Maximal Inequality in the Column Space}\label{Sec:ColumnSpaceMaximalInequality}
In this section, we deal with the maximal inequality in the column space $L_{p}(\M;\ell_\infty^c)$ for the averages in Eq. \eqref{Eq:ModulatedWeightedAverageForLamperti} with $\mathbf{b}=\mathbf{d}=\mathbf{1}$ and $\mathbf{w}\in W_q^\alpha$. We first recall the following result, which will be used later.

\begin{thm}[{\cite[Theorem 3.3]{HRW23}}]\label{Thm:StructureOfLamperti}
For $1\leq p<\infty$, let $T:L_p(\M)\rightarrow L_p(\M)$ be a Lamperti operator of norm $C$.
Then there exist, uniquely, a partial isometry $w\in\M$, a positive self-adjoint
operator $b$ affiliated with $\M$, and a normal Jordan $*$-homomorphism
$J:\M\rightarrow\M$ such that 
\begin{enumerate}
    \item $w^*w=J(1)=s(b)$. Moreover, if $T$ is positive, then $w=J(1)=s(b)$;
    \item every spectral projection of $b$ commutes with $J(x)$ for all $x\in\M$;
    \item $T(x)=wbJ(x)$ for $x\in\mathcal{S}(\M)$;
    \item $\tau(b^p J(x))\leq C\tau(x)$ for all $x\in\M_+$; moreover, if $T$ is isometric, then equality holds with $C = 1$.
   \end{enumerate}
\end{thm}

\noindent Recall from \cite[\S 4]{HRW23} that
\begin{align*}
\mathbb{CSS}^{+} (L_p(\M)):
=\{T:L_p(\M)\rightarrow L_p(\M): T\text{  is positive, completely Lamperti contraction}\}.
\end{align*}
We denote the strong operator closure of the convex hull of $\mathbb{CSS}^+(L_p(\M))$ by
\begin{align*}
\mathcal{LCC}_p
=\overline{\text{conv}}^{s.o.t.}\mathbb{CSS}^+(L_p(\M)).
\end{align*}

\noindent Note that by \cite[Proposition 4.5]{HRW23}, for a positive Lamperti contraction $T:L_p(\M)\rightarrow L_p(\M)$, the following  conditions are equivalent: 
\begin{enumerate}
    \item $T\in\mathbb{CSS}^+(L_p(\M))$;
    \item $T$ is $2$-positive;
    \item the Jordan homomorphism $J$ in
Theorem \ref{Thm:StructureOfLamperti} is a $\ast$-homomorphism.
\end{enumerate}

The following lemma is a key step in proving the column-space maximal inequality. It is related to \cite[Proposition 7.9]{HLRX26}, which constructs Lamperti representations on $L_\gamma(\M)$ by replacing the coefficient $b_g$ with $b_g^{p/\gamma}$ in the finite von Neumann algebra setting.
Here, we consider a single positive, completely Lamperti contraction in the setting of a semifinite von Neumann algebra and show that the map $x\mapsto b^2 J(x)$ extends to a positive,
completely Lamperti contraction on $L_{p/2}(\M)$. Moreover, this construction preserves isometries.

\begin{lem}\label{Lem:ExtensionOf2PositiveIsometryPolar}
Let $2\leq p<\infty$. Suppose $T\in \mathbb{CSS}^{+} (L_p(\M))$ has the decomposition $T(x)=wbJ(x)$, $x\in\mathcal{S}(\M)$, given by Theorem \ref{Thm:StructureOfLamperti}.
Then the densely defined linear map given by
\begin{align*}
\mathcal{S}(\M)\ni x\mapsto b^2J(x)\in L_{\frac{p}{2}}(\M),
\end{align*}
extends uniquely to an element $\widetilde{T} \in \mathbb{CSS}^{+} (L_{p/2}(\M))$. 
Moreover, if $T$ is an isometry, then $\widetilde{T}$ is also an isometry.
\end{lem}

\begin{proof}
Let $S:\mathcal{S}(\M)\ni x\mapsto b^2J(x)\in L_{\frac{p}{2}}(\M)$ be densely defined operator. 
By Theorem \ref{Thm:StructureOfLamperti} (1), since $T$ is positive, we have $w=J(1)=s(b)$. Moreover, $J$ is a normal $*$-homomorphism on $\M$ by \cite[Proposition 4.5]{HRW23}. Note that every spectral projection of $b$
commutes with $J(\M)$. Therefore, 
for every $x\in\mathcal{S}(\M)$, we have 
\begin{align*}
\abs{S(x)}
&=\bigl(J(x)^* b^4 J(x)\bigr)^{\frac{1}{2}}
=b^2 J(\abs{x}).
\end{align*}
Hence, by functional calculus, 
\begin{align*}
\abs{S(x)}^{\frac{p}{2}}
&=b^p J\bigl(\abs{x}^{\frac{p}{2}}\bigr), \qquad x\in \mathcal{S}(\M).
\end{align*}
Consequently, the trace estimate in Theorem \ref{Thm:StructureOfLamperti}, applied to $\abs{x}^{\frac{p}{2}}\in\mathcal{S}(\M)_+$, gives
\begin{align}\label{Eq:IsometryExtension}
\norm{S(x)}_{\frac{p}{2}}^{\frac{p}{2}}
=\tau\left(b^p J\bigl(\abs{x}^{\frac{p}{2}}\bigr)\right)
\leq \tau\bigl(\abs{x}^{\frac{p}{2}}\bigr)
=\norm{x}_{\frac{p}{2}}^{\frac{p}{2}},\qquad  x\in\mathcal{S}(\M).
\end{align}
Thus, the densely defined operator $S$ extends uniquely to a contraction $\widetilde{T}$ on $L_{p/2}(\M)$.

We next show that $\widetilde{T}$ is positive.  If $x\in\mathcal{S}(\M)_+$, then
\begin{align*}
\widetilde{T}(x)=b^2J(x)\geq 0,
\end{align*}
since $b^2$ and $J(x)$ are positive and strongly commute. Now, let $y\in L_{p/2}(\M)_+$ be arbitrary. Choose a sequence $(y_n)_{n\geq 0}\subseteq\mathcal{S}(\M)_+$ such that
$\norm{y_n-y}_{p/2}\longrightarrow 0$. Since $\widetilde{T}$ is a contraction, $\norm{\widetilde{T}(y_n)-\widetilde{T}(y)}_{\frac{p}{2}}\rightarrow 0$. Now, the positive cone of $L_{p/2}(\M)$ is norm closed and $\widetilde{T_n}(y)\geq 0$ for all $n \geq 0$ therefore, $\widetilde{T}(y)\geq 0$ . Thus, $\widetilde{T}$ is positive. Moreover, by \cite[Remark 3.4 and Theorem 3.7]{HRW23}, $\widetilde{T}$ is completely Lamperti. Therefore, $\widetilde{T}\in\mathbb{CSS}^{+}(L_{p/2}(\M))$.

In addition, if $T$ is an isometry, then by Theorem \ref{Thm:StructureOfLamperti}, equality holds in Eq. \eqref{Eq:IsometryExtension}. Therefore, 
\begin{align*}
\norm{\widetilde{T}(x)}_{\frac{p}{2}}
=\norm{x}_{\frac{p}{2}},
\qquad x\in\mathcal{S}(\M).
\end{align*}
By density, the extension $\widetilde{T}$ is an isometry on $L_{p/2}(\M)$.
This completes the proof.
\end{proof}

\begin{lem}\label{Lem:WidetildePowerk}
Let $2\leq p<\infty$ and $k\geq 0$. For $T\in \mathbb{CSS}^{+} (L_p(\M))$, let $\widetilde{T}\in \mathbb{CSS}^{+} (L_{\frac{p}{2}}(\M))$ as in Lemma \ref{Lem:ExtensionOf2PositiveIsometryPolar}. Then for $x\in L_p(\M)_+$, we have $\widetilde{T}^k(x^2)=[T^k(x)]^2$.
\end{lem}
\begin{proof}

Let $T:L_p(\M)\longrightarrow L_p(\M)$ be a $2$-positive Lamperti contraction with decomposition
\begin{align*}
T(y)=wbJ(y),\qquad y\in\mathcal{S}(\M),
\end{align*}
as in Theorem \ref{Thm:StructureOfLamperti}.
Let $\widetilde{T}$ denote the positive contraction on $L_{p/2}(\M)$ obtained in
Lemma  \ref{Lem:ExtensionOf2PositiveIsometryPolar} given by 
\begin{align*}
\widetilde{T}(y)=b^2J(y),\qquad y\in\mathcal{S}(\M).
\end{align*}
Since $T$ is positive, $w=s(b)$, and $J$ is a
$\ast$-homomorphism, we have
\begin{align*}
\widetilde{T}(y^2)=[T(y)]^2,
\qquad y\in\mathcal{S}(\M)_+.
\end{align*}

For $x\in L_p(\M)_+$, there exists a sequence $x_n\in\mathcal{S}(\M)_+$ such that $x_n\rightarrow x$ in $\norm{\cdot}_p$. Note that $x_n^2\in\mathcal{S}(\M)_+$, $x^2\in L_{\frac{p}{2}}(\M)_+$ and $x_n^2 \rightarrow x^2$ in $\norm{\cdot}_{\frac{p}{2}}$. Since $T(x_n)\rightarrow T(x)$ in $\norm{\cdot}_{p}$, $[T(x_n)]^2 \rightarrow [T(x)]^2$ in $\norm{\cdot}_{\frac{p}{2}}$. Again $\widetilde{T}$ is continuous on $L_{\frac{p}{2}}(\M)$. Thus, $\widetilde{T}(x_n^2) \rightarrow \widetilde{T}(x^2)$ in $\norm{\cdot}_{p/2}$. Thus,
\begin{align*}
\widetilde{T}(x^2)=[T(x)]^2, \qquad x\in L_p(\M)_+.    
\end{align*}
Since $T$ is positive, the above identity can be applied successively to $T^j(x)$. Hence, by induction, one can show that
\begin{align*}%\label{Eq:TTilde}
\widetilde{T}^k(x^2)
=[T^k(x)]^2,
\qquad x\in L_p(\M)_+,\quad k\geq 0.
\end{align*}
We omit the details to the reader.    
\end{proof}

We need the following Cauchy–Schwarz-type inequality, which will be used in subsequent proofs.

\begin{lem}\label{Lem:CStypeInequality}
Let $1\leq p\leq\infty$. For $1\leq i \leq n$,  let $\lambda_i \in \mathbb{R}$ and $u_i \in L_p(\M)_+$. Then
    \begin{align}\label{Eq:C-Sinequalityoperator}
        \left( \sum_{i=1}^n\lambda_i u_i\right)^2 
        \leq \left(\sum_{i = 1}^n \lambda_i^2\right)\left(\sum_{i = 1}^n u_i^2\right).
    \end{align}
\end{lem}

\begin{thm}\label{Thm:ColumnIsometry}
For $\alpha>0$ and $1<q\leq \infty$, let
$\mathbf{w}\in W^\alpha_q$. Let $\max\{\frac{2q^\prime}{\alpha}, 2q^\prime\}<p<\infty$, where $q^\prime$ is the conjugate index of $q$. Suppose $T\in \mathbb{CSS}^{+} (L_{p}(\M))$. Let $C_{\alpha, \frac{p}{2}, q}>0$ be the constant as in Theorem \ref{Thm:MaximalInequalityForPositiveLamperti}. Then, we have
\begin{align}\label{Eq:ColumnMaximalInequalityScalar}
\norm{\big(M_n(\mathbf{1},\mathbf{1},\mathbf{w},T,\alpha)x\big)_{n\geq 0}}_{L_p(\M;\ell^c_\infty)}
\leq \sqrt{\abs{w}_q^\alpha C_{\alpha, \frac{p}{2}, q}}\norm{x}_{p},
\qquad \forall x\in L_p(\M).
\end{align}

\end{thm}

\begin{proof}
To prove Eq. \eqref{Eq:ColumnMaximalInequalityScalar},
it suffices to consider nonnegative weight sequences $\mathbf{w}\in W_q^\alpha$ and positive elements $x\in L_p(\M)_+$. Indeed, every sequence in $W_q^\alpha$ is a linear combination of four nonnegative sequences
in $W_q^\alpha$, and every element of $L_p(\M)$ is a linear combination of four positive elements. The general case then follows by linearity and the triangle inequality in $L_p(\M;\ell_\infty^c)$,
with an adjustment of the constant.

We now show the existence of a positive constant $C_{\alpha,p/2,q}$, depending only on the parameters $\alpha$, $p$, and $q$, such that
Eq. \eqref{Eq:ColumnMaximalInequalityScalar} 
holds for every $x \in L_p(\M)_+$. 

Fix $N\in\mathbb{N}$ and $1\leq n\leq N$.
Let $x \in L_p(\M)_+$. Then 
\begin{align}\label{Eq:ColumnSquare}
\nonumber\left( M_n(\mathbf{1},\mathbf{1}, \mathbf{w}, T, \alpha)x\right)^2
\nonumber{=}&\left(\sum_{k=0}^n\left(\frac{A_{n-k}^{\alpha-1}}{A_n^\alpha}w_k\right)^\frac{1}{2}\left(\frac{A_{n-k}^{\alpha-1}}{A_n^\alpha} w_k\right)^\frac{1}{2} T^k x\right)^2 \\
\nonumber\underset{(\text{Eq. \eqref{Eq:C-Sinequalityoperator}})}{\leq}& \left(\sum_{k=0}^n \frac{A_{n-k}^{\alpha-1}}{A_n^\alpha} w_k\right)  \left(\sum_{k=0}^n\frac{A_{n-k}^{\alpha-1}}{A_n^\alpha} w_k (T^k x)^2\right) \\
\nonumber\leq &\left(\sum_{k=0}^n \left(\frac{A_{n-k}^{\alpha-1}}{A_n^\alpha}\right)^\frac{1}{q} w_k \left(\frac{A_{n-k}^{\alpha-1}}{A_n^\alpha}\right)^\frac{1}{q^\prime}\right)  \left(\sum_{k=0}^n\frac{A_{n-k}^{\alpha-1}}{A_n^\alpha} w_k (T^k x)^2\right)\\
\nonumber\leq &\left(\sum_{k=0}^n \frac{A_{n-k}^{\alpha-1}}{A_n^\alpha} w_k^q \right)^\frac{1}{q} \left(\sum_{k=0}^n \frac{A_{n-k}^{\alpha-1}}{A_n^\alpha}\right)^\frac{1}{q^\prime} \left(\sum_{k=0}^n\frac{A_{n-k}^{\alpha-1}}{A_n^\alpha} w_k (T^k x)^2\right)\\
\nonumber= &\left(\frac{1}{A_n^\alpha}\sum_{k=0}^n A_{n-k}^{\alpha-1} w_k^q\right)^\frac{1}{q} 
\left(\frac{1}{A_n^\alpha}\sum_{k=0}^n A_{n-k}^{\alpha-1} w_k (T^k x)^2\right)\\
\leq&\abs{w}_q^\alpha \left(\frac{1}{A_n^\alpha}\sum_{k=0}^n A_{n-k}^{\alpha-1} w_k (T^k x)^2\right).
\end{align}

Let $\widetilde{T}\in \mathbb{CSS}^{+} (L_{\frac{p}{2}}(\M))$ be as in Lemma \ref{Lem:ExtensionOf2PositiveIsometryPolar}. 
Then,
\begin{align}\label{Eq:MaximalInequality2}
\norm{\big(M_n(\mathbf{1},\mathbf{1},\mathbf{w},T,\alpha)x\big)_{0\leq n\leq N}}_{L_p(\M;\ell^c_\infty)}^2
=&\norm{\big(\abs{M_n(\mathbf{1},\mathbf{1},\mathbf{w},T,\alpha)x}^2\big)_{0\leq n\leq N}}_{L_{p/2}(\M;\ell_\infty)}\\
\nonumber=&\norm{\left(\big(M_n(\mathbf{1},\mathbf{1},\mathbf{w},T,\alpha)x\big)^2\right)_{0\leq n\leq N}}_{L_{p/2}(\M;\ell_\infty)}\\
\nonumber\underset{(\text{Eq. \eqref{Eq:ColumnSquare}})}{\leq}& \abs{w}_q^\alpha \norm{\left(\frac{1}{A_n^\alpha}\sum_{k=0}^n A_{n-k}^{\alpha-1} w_k (T^k x)^2\right)_{0\leq n\leq N}}_{L_{\frac{p}{2}}(\M;\ell_\infty)}\\
\nonumber\underset{(\text{Lemma \ref{Lem:WidetildePowerk}})}{=}&\abs{w}_q^\alpha \norm{\left(\frac{1}{A_n^\alpha}\sum_{k=0}^n A_{n-k}^{\alpha-1} w_k \widetilde{T}^k(x^2)\right)_{0\leq n\leq N}}_{L_{\frac{p}{2}}(\M;\ell_\infty)}\\
\nonumber=&\abs{w}_q^\alpha \norm{\left(M_n(\mathbf{1},\mathbf{1},\mathbf{w}, \widetilde{T}, \alpha )(x^2)\right)_{0\leq n\leq N}}_{L_{\frac{p}{2}}(\M;\ell_\infty)}.
\end{align}
By Lemma \ref{Lem:ExtensionOf2PositiveIsometryPolar}, $\widetilde{T}\in \mathbb{CSS}^{+} (L_{p/2}(\M))\subseteq  \mathcal{LC}_{p/2}$. Thus, by Theorem \ref{Thm:MaximalInequalityForPositiveLamperti}, there exists a constant $C_{\alpha, \frac{p}{2}, q}>0$ depending only on $p,q$ and $\alpha$ such that 
\begin{align}\label{MaximalColumnInequality1}
\norm{\left(M_n(\mathbf{1},\mathbf{1},\mathbf{w}, \widetilde{T}, \alpha )(x^2)\right)_{0\leq n\leq N}}_{L_{\frac{p}{2}}(\M;\ell_\infty)}^2
\leq C_{\alpha, \frac{p}{2}, q}\norm{x^2}_{p/2}
= C_{\alpha,\frac{p}{2}, q}\norm{x}_{p}^2.  \end{align}
Therefore, by Eqs. \eqref{Eq:MaximalInequality2} and \eqref{MaximalColumnInequality1}, we have
\begin{align*}
\norm{\big(M_n(\mathbf{1},\mathbf{1},\mathbf{w},T,\alpha)x\big)_{0\leq n\leq N}}_{L_p(\M;\ell^c_\infty)}
\leq \sqrt{\abs{w}_q^\alpha C_{\alpha, \frac{p}{2}, q}}\norm{x}_{p}.
\end{align*}
By Eq. \eqref{Eq:FiniteSupInfinite} and the above inequality,
we obtain Eq. \eqref{Eq:ColumnMaximalInequalityScalar}.
This completes the proof.
\end{proof}

The following theorem  (Theorem \ref{Thm:ColumnCSS}) establishes a column-space maximal
inequality for modulated $(C,\alpha)$-ergodic averages

\begin{proof}[Proof of Theorem \ref{Thm:ColumnCSS}]
As before, it suffices to consider $x\in L_p(\M)_+$ and a nonnegative weight sequence $\mathbf{w}\in W_q^\alpha$. We prove the theorem in two steps.

\vspace{2mm}

\noindent\textbf{Step 1}:
In this step, we prove that Eq. \eqref{Eq:ColumnMaximalInequalityScalar2} holds for every $T\in \text{conv }\mathbb{CSS}^{+} (L_p(\M))$.

\vspace{2mm}

\noindent Let $T\in \text{conv }\mathbb{CSS}^{+} (L_p(\M))$. Then there exist $T_i\in \mathbb{CSS}^{+} (L_p(\M))$ and $\lambda_i\in (0,1)$, $1\leq i\leq j$, such that 
\begin{align*}
 T=\sum_{i=1}^{j}\lambda_i T_i,  
\end{align*}
where $\sum_{i=1}^{j}\lambda_i=1$. For $1\leq i\leq j$, let $\widetilde{T_i}\in \mathbb{CSS}^{+} (L_{p/2}(\M))$ be as in Lemma \ref{Lem:ExtensionOf2PositiveIsometryPolar}.
Denote 
\begin{align*}
\widetilde{T}=\sum_{i=1}^{j}\lambda_i \widetilde{T_i}.  
\end{align*}
Note that $\widetilde{T}\in \text{conv }\mathbb{CSS}^{+} (L_\frac{p}{2}(\M)) \subseteq  \mathcal{LC}_{p/2}$. 
Let $C_{\alpha, \frac{p}{2}, q}>0$ be the constant as in Theorem \ref{Thm:MaximalInequalityForPositiveLamperti}.
By Theorem \ref{Thm:MaximalInequalityForPositiveLamperti}, we have
\begin{align}\label{MaximalColumnInequality2}
\norm{\left(M_n(\mathbf{1},\mathbf{1},\mathbf{w}, \widetilde{T}, \alpha )(x^2)\right)_{n\geq 0}}_{L_{\frac{p}{2}}(\M;\ell_\infty)}
\leq C_{\alpha, \frac{p}{2}, q}\norm{x^2}_{p/2}
\leq C_{\alpha,\frac{p}{2}, q}\norm{x}_{p}^2.    
\end{align} 
On the other hand, we have 
\begin{align}\label{Eq:ConvexPower}
(Tx)^2
=\left(\sum_{i=1}^j \lambda_i^\frac{1}{2} \lambda_i^\frac{1}{2} T_i(x)\right)^2
\underset{(\text{Eq. \eqref{Eq:C-Sinequalityoperator}})}{\leq} \left(\sum_{i=1}^j \lambda_i\right) \left(\sum_{i=1}^j \lambda_i (T_ix)^2\right)
=\sum_{i=1}^j \lambda_i \widetilde{T_i}(x^2).
\end{align}
Now we show by induction that 
\begin{align}\label{Eq:ConvexPower1}
(T^k x)^2
 \leq  \left(\sum_{i=1}^j \lambda_i \widetilde{T_i}\right)^k (x^2).     
\end{align}
Let us assume that Eq. \eqref{Eq:ConvexPower1} is true for some $k\in \mathbb{N}$. Note that 
\begin{align*}
(T^{k+1} x)^2
= \left(T(T^k x)\right)^2
\underset{(\text{Eq. }\eqref{Eq:ConvexPower})}\leq & \left(\sum_{i=1}^j \lambda_i \widetilde{T_i}\right) (T^k x)^2\\
\leq& \left(\sum_{i=1}^j \lambda_i \widetilde{T_i}\right) \left(\sum_{i=1}^j \lambda_i \widetilde{T_i}\right)^k (x^2)\\
= &\left(\sum_{i=1}^j \lambda_i \widetilde{T_i}\right)^{k+1} (x^2).     
\end{align*}
Therefore, by the induction hypothesis, Eq. \eqref{Eq:ConvexPower1} holds true.

\noindent Fix $N\in\mathbb{N}$ and $0\leq n\leq N$. By a similar calculation as in Eq. \eqref{Eq:ColumnSquare}, note that
\begin{align*}%\label{Eq:ColumnSquare2}
\nonumber \norm{\big(M_n(\mathbf{1},\mathbf{1},\mathbf{w},T,\alpha)x\big)_{0\leq n\leq N}}_{L_p(\M;\ell^c_\infty)}^2
\leq& \abs{w}_q^\alpha \norm{\left(\frac{1}{A_n^\alpha}\sum_{k=0}^n A_{n-k}^{\alpha-1} w_k (T^k x)^2\right)_{0\leq n\leq N}}_{L_{\frac{p}{2}}(\M;\ell_\infty)}\\
\nonumber \underset{(\text{Eq. }\eqref{Eq:ConvexPower1})}{\leq}& \abs{w}_q^\alpha \norm{\left(\frac{1}{A_n^\alpha}\sum_{k=0}^n A_{n-k}^{\alpha-1} w_k \left(\sum_{i=1}^j \lambda_i \widetilde{T_i}\right)^k (x^2)\right)_{0\leq n\leq N}}_{L_{\frac{p}{2}}(\M;\ell_\infty)}\\
\nonumber\leq & \abs{w}_q^\alpha \norm{\left(M_n(\mathbf{1},\mathbf{1},\mathbf{w}, \widetilde{T}, \alpha )(x^2)\right)_{0\leq n\leq N}}_{L_{\frac{p}{2}}(\M;\ell_\infty)}\\
\underset{(\text{Eq. }\eqref{MaximalColumnInequality2})}{\leq} & \abs{w}_q^\alpha C_{\alpha,\frac{p}{2}, q}\norm{x}_{p}^2.    
\end{align*}
By Eq. \eqref{Eq:FiniteSupInfinite} and the above inequality, we obtain that Eq. \eqref{Eq:ColumnMaximalInequalityScalar2} holds true for $T$. 

\vspace{2mm}

\noindent\textbf{Step 2}:
In this step, we prove that Eq. \eqref{Eq:ColumnMaximalInequalityScalar2} holds for every $T\in\mathcal{LCC}_p$. 

\vspace{2mm}

\noindent Fix $N\in\mathbb{N}$ and $0\leq n\leq N$. Let $T\in\mathcal{LCC}_p$. Then, there exists a sequence $\{T_j\}_{j \geq 0} \subseteq \text{conv }\mathbb{CSS}^{+} (L_p(\M))$ such that $T_j$ converges to $T$  in the strong operator topology. For any $x \in L_p(\M)$, note that
\begin{align*}
  &\norm{\big(M_n(\mathbf{1},\mathbf{1},\mathbf{w},T,\alpha)x\big)_{0\leq n \leq N}}_{L_p(\M;\ell^c_\infty)} \\
  &\leq \norm{\big(M_n(\mathbf{1},\mathbf{1},\mathbf{w},T_j,\alpha)x\big)_{0\leq n \leq N}}_{L_p(\M;\ell^c_\infty)} \\
  &\qquad\qquad + \norm{\big(M_n(\mathbf{1},\mathbf{1},\mathbf{w},T,\alpha)x- M_n(\mathbf{1},\mathbf{1},\mathbf{w},T_j,\alpha)x \big)_{0\leq n \leq N}}_{L_p(\M;\ell^c_\infty)}  \\
  &\leq \sqrt{\abs{w}_q^\alpha C_{\alpha,\frac{p}{2},q}}\norm{x}_p + \norm{\big(M_n(\mathbf{1},\mathbf{1},\mathbf{w},T,\alpha)x- M_n(\mathbf{1},\mathbf{1},\mathbf{w},T_j,\alpha)x \big)_{0\leq n \leq N}}_{L_p(\M;\ell^c_\infty)}.
\end{align*}
Since LHS of the above equation is independent of $j$, by letting $j \rightarrow \infty$, we have 
\begin{align*}
\norm{\big(M_n(\mathbf{1},\mathbf{1},\mathbf{w},T,\alpha)x\big)_{0\leq n \leq N}}_{L_p(\M;\ell^c_\infty)} 
\leq \sqrt{\abs{w}_q^\alpha C_{\alpha,\frac{p}{2},q}}\norm{x}_p, \qquad\forall x\in L_p(\M)_+.
\end{align*}
By Eq. \eqref{Eq:FiniteSupInfinite} and the above inequality, we obtain 
\begin{align*}
\norm{\big(M_n(\mathbf{1},\mathbf{1},\mathbf{w},T,\alpha)x\big)_{n\geq 0}}_{L_p(\M;\ell^c_\infty)} 
\leq \sqrt{\abs{w}_q^\alpha C_{\alpha,\frac{p}{2},q}}\norm{x}_p, \qquad\forall x\in L_p(\M)_+.
\end{align*}
For arbitrary $x$ and $\mathbf{w}$, by writing them as linear combinations of four positive elements,  Eq. \eqref{Eq:ColumnMaximalInequalityScalar2} holds true for $T$. This completes the proof.
\end{proof}

We now establish the column-space maximal inequality
for positive power-bounded completely Lamperti operators
whose adjoints are also Lamperti. In the finite setting,
Theorem \ref{Thm:PowerBoundedcolumnspace} extends the preceding column-space
estimate beyond the contractive case.

\begin{proof}[Proof of Theorem \ref{Thm:PowerBoundedcolumnspace}]
To prove the maximal inequality \eqref{Eq:MaximalForPowerBounded}, it suffices to consider $x\in L_p(\M)_+$. We may also assume that $\mathbf{w}\in W_q^\alpha$ is positive.

Since $T$ is doubly power-bounded, by Theorem \ref{Thm:DoublyLampertiDilation}, there exist a positive element $\theta_n\in \M$ and a positive Lamperti contraction $S$ such that
\begin{align*}
T^n(x)=\theta_n S^n(x), \qquad x\in L_p(\M),\ n\in\mathbb{N}.
\end{align*}
Recall that $S$ is given by
\begin{align*}
S(x)=\widetilde{b}\,J(x), \qquad x\in\M.
\end{align*}
Since $T$ is completely Lamperti, $J$ is a $\ast$-homomorphism. Arguing as in \cite[Remark 3.4]{HRW23}, we deduce that $S$ is a $2$-positive Lamperti operator; in particular, $S\in \mathbb{CSS}^{+} (L_p(\M))$.

Let $\widetilde{S}$ be the operator associated with $S$ given in Lemma \ref{Lem:ExtensionOf2PositiveIsometryPolar}. Then, for $x\in L_p(\M)_+$ and $n\in\mathbb{N}$, and by Lemma \ref{Lem:WidetildePowerk}, we have
\begin{align}\label{Eq:powerboundedmaximal2}
\abs{T^n(x)}^2=(S^n(x))^*\theta_n^2 S^n(x)\leq \norm{\theta_n}_{\infty}^2 \abs{S^n(x)}^2
\leq K^2 \abs{S^n(x)}^2\leq K^2 \widetilde{S}^n(x^2),   
\end{align}
where $\norm{\theta_n}_\infty=\norm{T^n}\leq K$ follows from Theorem \ref{Thm:DoublyLampertiDilation}.

As argued in Eq. \eqref{Eq:MaximalInequality2}, 
\begin{align}\label{Eq:powerboundedmaximal1}
\left(M_n(\mathbf{1}, \mathbf{1},\mathbf{w}, T, \alpha)x\right)^2 \leq K^2 \abs{w}_{q}^\alpha M_n(\mathbf{1}, \mathbf{1},\mathbf{w}, \widetilde{S}, \alpha)(x^2).   
\end{align}
Since $\widetilde{S}\in\mathbb{CSS}^{+}(L_{p/2}(\M))$, the result now follows from Theorem \ref{Thm:MaximalInequalityForPositiveLamperti}.
This completes the proof.
\end{proof}

\section{Maximal Inequality for Modulated $(C,\alpha)$-Ergodic Averages with Vector Valued Weights}\label{Sec:MaximalInequalityOperatorValued}

In this section, we study modulated $(C,\alpha)$-ergodic averages with operator-valued weights and establish a maximal inequality for these averages.

\begin{lem}\label{Lem:Commutivityofoperators}
Let $x \in L_0(\M)$ be a positive self-adjoint operator and let $b,d \in Z(\M)_+$. 
Then $bxd$, where the product is understood in the sense of the strong product of measurable operators, is a positive self-adjoint operator. Moreover, 
\begin{align*}
 bxd = dbx=(db)^{1/2}x(db)^{1/2}\qquad\text{ and }\qquad bxd\leq\norm{b}_\infty\norm{d}_\infty x. 
\end{align*}    
\end{lem}
\begin{proof}
The equality $bxd=dbx$ follows from the fact that $b,d$ are central, while the representation $(db)^{1/2}x(db)^{1/2}$ makes the positivity clear $($see, e.g., \cite[E9.21, pp. 268]{SZ19} and \cite[Proposition 2.2.12]{DPS23}$)$. We omit the details.   
\end{proof}

Finally, we extend the preceding scalar-weighted maximal
inequalities to $(C,\alpha)$-ergodic averages with
center-valued weights in Theorem \ref{Thm:MaximalInequalityForLampertiVectorWeightedSequenceSpace}. By adapting the techniques of
\cite{CDS26}, we prove strong-type and column-space
estimates for operators in $\mathcal{LC}_p$ and positive
power-bounded doubly Lamperti operators, assuming that
at least one weight sequence is bounded. The proof follows the approach of \cite{CDS26}, using
the scalar-weighted strong-type and column-space maximal
inequalities established above.

\begin{proof}[Proof of Theorem \ref{Thm:MaximalInequalityForLampertiVectorWeightedSequenceSpace}]
Suppose $\mathbf{d}=\{d_k\}_{k\geq 0}$ is bounded.
To prove this result, it is enough to assume that $x\in L_p(\M)_+$.

For $k\geq 0$, define 
\begin{align*}
w_k=\norm{b_k d_k}_\infty
\qquad\text{ and }\qquad 
\widetilde{b}_k
=\begin{cases}
\frac{b_k d_k}{\norm{b_k d_k}_\infty },\qquad &\text{ if }    \norm{b_k d_k}_\infty\neq 0;\\
 0, \qquad &\text{ otherwise}. 
\end{cases}
\end{align*}
Then $\mathbf{\widetilde{b}}:=\{\widetilde{b}_k\}_{k\geq 0}$ is a $\mathcal{Z}(M)$-valued uniformly bounded sequence bounded by $1$ and $\mathbf{w}=\{w_k\}_{k\geq 0}$ is an nonnegative element in $W_q^\alpha$. Indeed, $\mathbf{w}\in W_q^\alpha$ follows from the assumption $\mathbf{b}\in W_q^\alpha(\mathcal{Z}(\mathcal{M}))$ and $\mathbf{d}$ is bounded. 
Consequently, we have
\begin{align*}
M_n(\mathbf{b},\mathbf{d}, \mathbf{1}, T, \alpha)x =M_n(\mathbf{\widetilde{b}},\mathbf{1}, \mathbf{w}, T, \alpha)x.
\end{align*}
Thus, to prove the results in the statement, it is enough to show $(i)$ and $(ii)$ hold for the  averages $M_n(\mathbf{b},\mathbf{1}, \mathbf{w}, T, \alpha)$, where $\mathbf{b}=\{b_k\}_{k\geq 0}$ is a
$\mathcal{Z}(M)$-valued uniformly bounded sequence bounded by $1$ and 
$\mathbf{w}=\{w_k\}_{k\geq 0}$ is an nonnegative element in $W_q^\alpha$.

Since $\sup_{k\geq 0}\norm{b_k}_{\infty}\leq 1$, we have $\RE(b_k)+1, \IM(b_k)+1\in \mathcal{Z}(\M)$ and
\begin{align*}
0\leq \RE(b_k)+1\leq 2 \quad\text{ and } \quad 0\leq \IM(b_k)+1\leq 2, \qquad\forall k\geq 0. 
\end{align*}
Consequently, it follows from Lemma \ref{Lem:Commutivityofoperators}, that 
\begin{align}\label{Eq:ReImInequality}
0\leq \left(\RE(b_k)+1\right)x\leq 2x \quad\text{ and }\quad 0\leq \left(\IM(b_k)+1\right)x\leq 2x, \qquad\forall k\geq 0.    
\end{align}
By linearity of $T$, we can write 
\begin{align*}
M_n(\mathbf{b},\mathbf{1}, \mathbf{w}, T, \alpha) x
=&M_n(\RE(\mathbf{b})+\mathbf{1},\mathbf{1}, \mathbf{w}, T, \alpha) x 
+  i M_n(\IM(\mathbf{b})+\mathbf{1},\mathbf{1}, \mathbf{w}, T, \alpha) x \\
&\qquad-(1+i)M_n(\mathbf{1},\mathbf{1}, \mathbf{w}, T, \alpha) x.
\end{align*}
Since $T$ is positive, we have 
\begin{align*}
0\leq M_n(\RE(\mathbf{b})+\mathbf{1},\mathbf{1}, \mathbf{w}, T, \alpha) x 
\leq 2 M_n(\mathbf{1},\mathbf{1}, \mathbf{w}, T, \alpha) x
\end{align*}
and 
\begin{align*}
0\leq  M_n(\IM(\mathbf{b})+\mathbf{1},\mathbf{1}, \mathbf{w}, T, \alpha) x 
 \leq 2M_n(\mathbf{1},\mathbf{1}, \mathbf{w}, T, \alpha) x.
 \end{align*}
By using the triangle inequality, we have
\begin{align*}
\norm{\left(M_n(\mathbf{b}, \mathbf{1}, \mathbf{w},T, \alpha)x\right)_{n\geq 0}}_{L_p(\mathcal{M}; \ell_{\infty})}
\leq 6 \norm{\left(M_n(\mathbf{1}, \mathbf{1}, \mathbf{w},T, \alpha)x\right)_{n\geq 0}}_{L_p(\mathcal{M}; \ell_{\infty})}.
\end{align*}

Now the conclusion in $(a)$ follows from Theorem \ref{Thm:MaximalInequalityForPositiveLamperti} and conclusion in $(b)$ follows from Theorem \ref{Thm:PowerBounded}.  
The same conclusion holds when $\mathbf{b}=\{b_k\}_{k\geq 0}$ is bounded, by an analogous argument. 

\vspace{2mm}

\noindent Now we deal with $(ii)$. Note that by the triangle inequality, we have
\begin{align}\label{Eq:REIMColumnSpaceMaximalInequality}
\norm{(M_n(\mathbf{b},\mathbf{1}, \mathbf{w}, T, \alpha) x)_{n\geq 0}}_{L_p(\M;\ell_\infty^c)}
&\leq \norm{(M_n(\RE(\mathbf{b})+\mathbf{1},\mathbf{1}, \mathbf{w}, T, \alpha) x)_{n\geq 0}}_{L_p(\M;\ell_\infty^c)} \\
\nonumber &\qquad+\norm{(M_n(\IM(\mathbf{b})+\mathbf{1},\mathbf{1}, \mathbf{w}, T, \alpha) x)_{n\geq 0}}_{L_p(\M;\ell_\infty^c)} \\
\nonumber &\qquad+2 \norm{(M_n(\mathbf{1},\mathbf{1}, \mathbf{w}, T, \alpha) x)_{n\geq 0}}_{L_p(\M;\ell_\infty^c)}.
\end{align}
Using similar arguments as in Eqs. \eqref{Eq:ColumnSquare} and \eqref{Eq:MaximalInequality2}, we have
\begin{align*}
&\norm{\left(M_n(\RE(\mathbf{b})+\mathbf{1},\mathbf{1}, \mathbf{w}, T, \alpha) x\right)_{n\geq 0}}_{L_p(\M; \ell_\infty^c)}^2 \\
&\leq |w|_q^\alpha  \norm{\left(\frac{1}{A_n^\alpha}\sum
    _{k=0}^nA_{n-k}^{\alpha-1}w_k\widetilde{T}^k((\RE(b)+1)x)^2\right)_{n\geq 0}}_{L_{\frac{p}{2}}(\M; \ell_\infty)} \\
&\underset{(\text{Lemma \ref{Lem:Commutivityofoperators} and Eq. \eqref{Eq:ReImInequality}})}{\leq} 4|w|_q^\alpha  \norm{\left(\frac{1}{A_n^\alpha}\sum_{k=0}^nA_{n-k}^{\alpha-1}w_k\widetilde{T}^k(x^2)\right)_{n\geq 0}}_{L_{\frac{p}{2}}(\M; \ell_\infty)} \\
&\underset{(\text{Eq. \eqref{Eq:Maximalinequalitylamperti}})}{\leq} 4|w|_q^\alpha C_{\alpha,\frac{p}{2},q}\norm{x^2}_{\frac{p}{2}}\\
&= 4|w|_q^\alpha C_{\alpha,\frac{p}{2},q}\norm{x}_p^2.
\end{align*}
Consequently, we have
\begin{align}\label{Eq:ReImfinal1}
\norm{\left(M_n(\RE(\mathbf{b})+\mathbf{1},\mathbf{1}, \mathbf{w}, T, \alpha) x\right)_{n\geq 0}}_{L_p(\M;\ell_\infty^c)}
\leq 2\sqrt{|w|_q^\alpha C_{\alpha,\frac{p}{2},q}}\norm{x}_p.
\end{align}
By a similar argument as above, we have
\begin{align}\label{Eq:ReImfinal2}
\ \norm{\left(M_n(\IM(\mathbf{b})+\mathbf{1},\mathbf{1}, \mathbf{w}, T, \alpha) x\right)_{n\geq 0}}_{L_p(\M;\ell_\infty^c)}
\leq 2\sqrt{|w|_q^\alpha C_{\alpha,\frac{p}{2},q}}\norm{x}_p.
\end{align}
Since $x\in L_p(\M)_+$, by Theorem \ref{Thm:ColumnCSS}, we have
\begin{align}\label{Eq:ReImfinal3}
\norm{(M_n(\mathbf{1},\mathbf{1}, \mathbf{w}, T, \alpha) x)_{n\geq 0}}_{L_p(\M;\ell_\infty^c)} 
\leq \sqrt{|w|_q^\alpha C_{\alpha,\frac{p}{2},q}}\norm{x}_p.  
\end{align}
By Eqs. \eqref{Eq:REIMColumnSpaceMaximalInequality}, \eqref{Eq:ReImfinal1}, \eqref{Eq:ReImfinal2} and \eqref{Eq:ReImfinal3}, we have
\begin{align*}
\norm{(M_n(\mathbf{b},\mathbf{1}, \mathbf{w}, T, \alpha) x)_{n\geq 0}}_{L_p(\M;\ell_\infty^c)} 
\leq 6 \sqrt{|w|_q^\alpha C_{\alpha,\frac{p}{2},q}}\norm{x}_p.      
\end{align*}
Now for an arbitrary $x\in L_{p}(\M)$, by writing $x$ as a linear combination of four positive elements, we have
\begin{align}\label{Eq:Weightedmaximalinequalitycolumnspace}
\norm{(M_n(\mathbf{b},\mathbf{1}, \mathbf{w}, T, \alpha) x)_{n\geq 0}}_{L_p(\M;\ell_\infty^c)} 
\leq 24 \sqrt{|w|_q^\alpha C_{\alpha,\frac{p}{2},q}}\norm{x}_p.      
\end{align}

Finally, for condition $(b)$, by using a similar argument as in Eqs. \eqref{Eq:powerboundedmaximal2} and \eqref{Eq:powerboundedmaximal1}, we get 
\begin{align*}
&\norm{(M_n(\RE(\mathbf{b})+\mathbf{1},\mathbf{1}, \mathbf{w}, T, \alpha) x)_{n\geq 0}}_{L_p(\M; \ell_\infty^c)}^2 \\
&\leq K^2|w|_q^\alpha  \norm{\left(\frac{1}{A_n^\alpha}\sum_{k=0}^nA_{n-k}^{\alpha-1}w_k\widetilde{S}^k\left(((\RE(b)+1)x)^2\right)\right)_{n\geq 0}}_{L_{\frac{p}{2}}(\M; \ell_\infty)} \\
&\underset{(\text{Lemma \ref{Lem:Commutivityofoperators} and Eq. \eqref{Eq:ReImInequality}})}{\leq} 4K^2|w|_q^\alpha  \norm{\left(\frac{1}{A_n^\alpha}\sum
    _{k=0}^nA_{n-k}^{\alpha-1}w_k\widetilde{S}^k(x^2)\right)_{n\geq 0}}_{L_{\frac{p}{2}}(\M; \ell_\infty)} \\
&\underset{(\text{Eq. \eqref{Eq:Maximalinequalitylamperti}})}{\leq} 4K^2|w|_q^\alpha C_{\alpha,\frac{p}{2},q}\norm{x^2}_{\frac{p}{2}}\\
&=4K^2|w|_q^\alpha C_{\alpha,\frac{p}{2},q}\norm{x}_p^2.
\end{align*}
Consequently, by an analogous argument as in Eqs. \eqref{Eq:REIMColumnSpaceMaximalInequality} -- \eqref{Eq:Weightedmaximalinequalitycolumnspace}, one can show that
\begin{align*}
\norm{(M_n(\mathbf{b},\mathbf{1}, \mathbf{w}, T, \alpha) x)_{n\geq 0}}_{L_p(\M;\ell_\infty^c)} 
\leq 24 K \sqrt{|w|_q^\alpha C_{\alpha,\frac{p}{2},q}}\norm{x}_p,\qquad\forall x\in L_p(\M).
\end{align*}
This completes the proof.
\end{proof}

\noindent \textbf{Acknowledgment: }
A. Chattopadhyay is supported by the Core Research Grant (CRG), File No: CRG/2023/004826, by the Science and Engineering Research Board(SERB), Department of Science \& Technology (DST).
D. De acknowledges support from the INSPIRE Research Grant (Ref. No. DST/INSPIRE/04/2024/003789), DST, Government of India. D. Shaw gratefully acknowledges the financial support provided by IIT Guwahati, Government of India. Also, all the authors would like to acknowledge the FIST Grant No.: SR/FST/MS-II/2024/183 (C) by the Department of Science \& Technology (DST), Government of India.

\end{document}